\documentclass[12pt]{extarticle}
\usepackage{amsmath, amsthm, amssymb, color}
\usepackage[colorlinks=true,linkcolor=blue,urlcolor=blue]{hyperref}
\usepackage{graphicx}
\usepackage{caption}
\usepackage{mathtools}
\usepackage{enumerate}
 \usepackage{comment}
\usepackage{verbatim}
\usepackage{tikz,tikz-cd,tikz-3dplot}
\usepackage{amssymb}
\usetikzlibrary{matrix}
\usetikzlibrary{arrows}
\usepackage{algorithm}
\usepackage[noend]{algpseudocode}
\usepackage{caption}
\usepackage[normalem]{ulem}
\usepackage{subcaption}
\usepackage{multicol}
\oddsidemargin \evensidemargin
\usepackage{makecell}
\usepackage{array}
\usepackage[shortlabels]{enumitem}
\usepackage{xcolor}
\usepackage{listings}
\usepackage{derivative}
\usepackage{thmtools}
\usepackage{thm-restate}
\usepackage[capitalize]{cleveref}

 \newtheorem{theorem}{Theorem}[section]

\newtheorem{proposition}[theorem]{Proposition}
\newtheorem{lemma}[theorem]{Lemma}
\newtheorem{corollary}[theorem]{Corollary}

\theoremstyle{definition}

\newtheorem{remark}[theorem]{Remark}

\newtheorem{example}[theorem]{Example}

\newcommand{\C}{\mathbb{C}}
\newcommand{\N}{\mathbb{N}}
\renewcommand{\P}{\mathbb{P}}
\newcommand{\R}{\mathbb{R}}
\newcommand{\Z}{\mathbb{Z}}
\DeclareMathOperator{\LOdeg}{LOdeg}
\DeclareMathOperator{\LOthresh}{LOthresh}
\newcommand{\set}[1]{\left\{#1\right\}}
\newcommand{\m}{{\vec{m}}}
\renewcommand{\r}{{\vec{r}}}
\renewcommand{\l}{{\vec{l}}}
\newcommand{\balpha}{{\vec{\alpha}}}
\newcommand{\bbeta}{{\vec{\beta}}}
\newcommand{\bgamma}{{\vec{\gamma}}}
\newcommand{\LL}{\mathcal{L}}
\renewcommand{\AA}{\mathcal{A}}
\newcommand{\BB}{\mathcal{B}}
\newcommand{\CC}{\mathcal{C}}
\newcommand{\MM}{\mathcal{M}}
\newcommand{\NN}{\mathcal{N}}
\newcommand{\PP}{\mathcal{P}}
\newcommand{\VV}{\mathcal{V}}

\newcommand{\OO}{\mathcal{O}}
\newcommand{\mm}{\mathfrak{m}}
\newcommand{\qq}{\mathfrak{q}}
\DeclareMathOperator{\Reg}{Reg}

\DeclareMathOperator{\aff}{aff}
\DeclareMathOperator{\pr}{pr}
\DeclareMathOperator{\codim}{codim}
\DeclareMathOperator{\length}{length}
\DeclareMathOperator{\Crit}{Crit}
\DeclareMathOperator{\diag}{diag}
\DeclareMathOperator{\rank}{rank}
\DeclareMathOperator{\Newt}{Newt}
\DeclareMathOperator{\conv}{conv}
\DeclareMathOperator{\norm}{norm}
\newcommand{\isom}{\cong}
\newcommand{\restr}[1]{\big|_{#1}}
\newcommand{\ratl}{\dashrightarrow} 
\DeclareMathOperator{\id}{id}
\renewcommand{\emptyset}{\varnothing}
\newcommand{\angles}[1]{\left\langle#1\right\rangle}

\DeclareMathOperator{\im}{im}
\DeclareMathOperator{\Vol}{Vol}
\DeclareMathOperator{\SL}{SL}

\title{\bf Linear Optimization Degrees of Varieties}
\author{Madeleine Goertz}
\date{}

\begin{document}
\maketitle

\begin{abstract} \noindent
We determine the algebraic degree of linear optimization over linear sections of a real algebraic variety. These degrees are bounded
above by the polar degrees of the projective closure. The gap can be large, as shown by our analysis for Segre-Veronese varieties. We derive an
exact formula for the sectional LO degrees of arbitrary Segre-Veronese varieties. This yields new bounds for the algebraic complexity 
of computing the Wasserstein distance to independence models in statistics.
\end{abstract}

\section{Introduction}
\label{sec:intro}

Let $X\subset\C^n$ be an irreducible affine variety of dimension $d<n$. A \emph{critical point} of a differentiable function 
on $X$ is a regular point of $X$ where the derivative of the function vanishes. The \emph{linear optimization (LO) degree} of $X$, denoted 
$\LOdeg(X)$, is the number of complex critical points of a generic linear function restricted to the regular locus of $X$. For any integer 
$i\geq 0$, the \emph{$i$-th sectional linear optimization degree} of $X$ is 
$$\sigma_i(X):=\LOdeg(X\cap H_1\cap\cdots\cap H_i),$$
where $H_1,\dots,H_i\subset\C^n$ are generic affine hyperplanes \cite{MRWW24}. In particular, $\sigma_0(X)$ is the LO degree of $X$,  
$\sigma_d(X)$ is the degree of $X$, and $\sigma_i(X)=0$ for all $i>d$.

\begin{example}\label{eg:2_3-degrees}
    Given the parametrization 
    \begin{equation}\label{eq:coin-flip-param}
        \psi(t)=(t^3,3t^2(1-t),3t(1-t)^2,(1-t)^3),
    \end{equation}
    we define a curve $X=\overline{\psi(\C)}\subset\C^4$ as the Zariski closure of the image of $\psi$. A generic linear functional
     has coefficients $c=(c_1,c_2,c_3,c_4)\in\C^4$, and the 
    restriction of this linear functional to $X$ is the dot product $f_c(t)=\langle c,\psi(t)\rangle $. Then $f'_c(t)$ is quadratic in $t$,
     which 
    has $2$ solutions for general $c$, so $\LOdeg(X)=\sigma_0(X)=2$. Slicing $X$ with a generic hyperplane 
    results in a generic cubic polynomial in $t$, so $\sigma_1(X)=3$. 
\end{example}

Sectional LO degrees provide practical upper bounds for linear optimization problems. By the parameter continuation theorem 
(e.g. \cite[Theorem 3.18]{BKS24}), $\sigma_i(X)$ is the upper bound for the number of critical points of any linear functional 
restricted to any codimension $i$ linear section of $X$. One application of this bound is to \emph{Wasserstein optimization} 
(e.g. \cite{CJM+20,CJM+21} or \cite[Chapter 5]{BKS24}). This is an optimization problem where the unit ball in the chosen metric 
is a convex polytope, so the problem decomposes into linear optimization over each face of the polytope. 
Hence sectional LO degrees provide upper bounds for the algebraic complexity of Wasserstein optimization to varieties. 

In \cite{CJM+21}, the authors consider a different upper bound for the complexity of Wasserstein optimization to varieties. They 
pass to the projective closure $\overline X\subset\mathbb P^n$ of $X$, and consider the \emph{polar degrees} of the projective 
variety $\overline X$. These polar degrees provide an upper bound, but this bound is not tight (see \cite[Table 4]{CJM+21}). With this motivation, we study in this 
paper the gap between the polar degrees of $\overline X$ and the sectional LO degrees of $X$. Furthermore, we derive an 
explicit formula for the sectional LO degrees of \emph{independence models}, a family of varieties studied in algebraic statistics.

The paper is organized as follows. In Section~\ref{sec:general-results}, we study the relationship between the polar degrees and 
sectional LO degrees for complex affine varieties. Our first result concerns the relationship between the discriminant of $\overline X$ 
and the LO degree of $X$. 

The affine space $\C^n$ has coordinates $x_1,\dots,x_n$, and let $x_0$ be the homogenizing coordinate on $\P^n$. The dual space $\P^{n\vee}$
 is the space of hyperplanes 
in $\P^n$. $\P^{n\vee}$ has coordinates $y_0,\dots,y_n$ and is identified with $\P^n$ via the canonical linear form 
$y_0x_0+\cdots+y_nx_n=0$. The \emph{dual 
variety of $\overline X$}, denoted $\overline X^\vee\subset\P^{n\vee}$, is the variety of hyperplanes in the dual space $\P^{n\vee}$
 which are tangent to $X$ at a regular point of $X$. When $\overline X^\vee$ is a hypersurface, the \emph{discriminant of 
 $\overline X$}, denoted $\Delta_{\overline X}$, is its defining polynomial. This is a polynomial in the variables $y_0,\dots,y_n$. 
 When $\codim(\overline X^\vee)>1$, we define $\Delta_{\overline X}=1$. 

\begin{theorem}\label{thm:discr-deg}
    The degree of $\Delta_{\overline X}$ as a polynomial in the variable $y_0$ with coefficients in $\C[y_1,\dots,y_n]$ is equal to
    the LO degree of $X$. Furthermore, the LO degree of $X$ is zero if and only if $\overline X^\vee$ is not a hypersurface.
\end{theorem}

\begin{example}\label{eg:2_3-discr}
    Continuing Example~\ref{eg:2_3-degrees}, we compute that the vanishing ideal of the projective closure $\overline X\subset\P^4$ is 
    $$\langle 3x_1x_3 - x_2^2, 9x_1x_4 - x_2x_3, 3x_2x_4 - x_3^2 , x_1 + x_2 + x_3 + x_4 - x_0\rangle.$$
    The dual variety $\overline X^\vee\subset\P^{4\vee}$ is a hypersurface, and its defining polynomial $\Delta_{\overline X}$ is 
    \begin{multline}
        (y_1 - 3y_2 + 3y_3 - y_4)^2\cdot y_0^2
        + 2  (y_1^2y_4 - 3y_1y_2y_3 - 3y_1y_2y_4 + 6y_1y_3^2 - 3y_1y_3y_4 + y_1y_4^2 + 2y_2^3- 3y_2^2y_3 \\
        + 6y_2^2y_4 - 3y_2y_3^2 - 3y_2y_3y_4 + 2y_3^3)\cdot y_0 +y_1^2y_4^2 - 6y_1y_2y_3y_4 + 4y_1y_3^3 + 4y_2^3y_4 - 3y_2^2y_3^2.
        \label{eq:2_3_discr}
    \end{multline}
    This is a polynomial of degree $2$ in $y_0$, so $\LOdeg(X)=\sigma_0(X)=2$. 
\end{example}

The next result concerns the relationship between the sectional LO degrees of $X$ and the polar degrees of $\overline X$. The \emph{conormal
 variety} $N_{\overline X}\subset\P^n\times\P^{n\vee}$ is the Zariski closure of the set of pairs $(x,H)$ where $x$ is a regular point of 
 $\overline X$ and 
 $H\in\P^{n\vee}$ represents a hyperplane which is tangent to $\overline X$ at $x$. The \emph{polar degrees} of $\overline X$ are nonnegative 
 integers $\delta_i(\overline X)$ for $i=0,1,\dots,d$, defined to be the bidegrees of $N_{\overline X}$. The \emph{$i$-th LO gap} is defined by $\mu_i(X):=\delta_i(\overline X)-\sigma_i(X)$.

Let $H_\infty=\set{x_0=0}\subset\P^n$ be the \emph{hyperplane at infinity}, which corresponds to the point $p_\infty=[1:0:\dots:0]\in\P^{n\vee}$. Let $F=N_{\overline X}\cap(\P^n\times\set{p_\infty})$ be the 
fiber of projection onto the second factor $\pr_2\colon N_{\overline X}\to\overline \P^{n\vee}$ over $p_\infty$, which may be empty. Let $d_F$ 
be the dimension of $F$. 

\begin{theorem}\label{thm:lo-gaps}
    Let $0\leq i\leq d$ be an integer. The LO gaps $\mu_i(X)$ satisfy the following.
    \begin{enumerate}[(a)]
        \item $\mu_i(X)\geq 0$ for all $i$. In other words, $\sigma_i(X)\leq\delta_i(\overline X)$ for all $i$. 
        \item If $d_F\geq 0$, then $d_F$ is the least index such that $\mu_i(X)=0$ for all $i>d_F$.
        \item The point $p_\infty\not\in\overline X^\vee$ if and only if $\mu_i(X)=0$ for all $i$ if and only if $F=\emptyset$, 
        in which case $d_F=-1$.
    \end{enumerate}
\end{theorem}
We define the \emph{LO threshold of $X$} to be $\LOthresh(X)=d_F+1$, the least index such that the sectional LO degrees and polar degrees agree 
for all $i\geq\LOthresh(X)$. Theorem~\ref{thm:lo-gaps} is a generalization of 
\cite[Proposition 6.2]{MRWW24}\footnote{We shift the indexing of the 
polar degrees down by $1$ from the indexing used in \cite{MRWW24}.}.

\begin{remark}\label{rem:lo-thresh-bound}
In Section~\ref{sec:general-results}, we see that the top nonzero polar degree $\delta_d(\overline X)$ is the degree of $\overline X$. Since 
$\sigma_d(X)$ is the degree of $X$, and the degrees of $X$ and $\overline X$ are the same, we have $\delta_d(\overline X)=\sigma_d(X)$, 
and so $\mu_d(X)=0$. Therefore $\LOthresh(X)\leq d$. 
\end{remark}

\begin{example}\label{eg:2_3-gaps}
    We continue Example~\ref{eg:2_3-discr}. In Section~\ref{sec:general-results}, we show that when the dual variety $\overline X^\vee$ is a hypersurface, the $0$-th polar degree 
    $\delta_0(\overline X)$ is the degree of $\overline X$, which is the degree of the homogeneous polynomial 
    $\Delta_{\overline X}$. From \eqref{eq:2_3_discr}, we see that $\delta_0(\overline X)=4$, so since $\sigma_0(X)=2$, the $0$-th 
    LO gap is $\mu_0(X)=2$. Since $X$ is a curve, $d=1$, so by Remark~\ref{rem:lo-thresh-bound}, the first polar degree is 
    $\delta_1(\overline X)=\sigma_1(X)=3$, the degree of the curve. Hence $\mu_1(X)=0$, and $\LOthresh(X)=1$.
\end{example}

In Section~\ref{sec:toric}, we derive a formula for the sectional LO degrees of toric varieties which satisfy certain conditions. 
This formula is computed using the \emph{mixed volume} of polytopes derived from the monomial parametrization of the toric variety.
These results are an application of \cite{LMR24} which studies the algebraic degree of sparse polynomial optimization. 
In Section~\ref{sec:parametric}, we extend these results to certain varieties which admit parametrizations by polynomial coordinate functions.

\begin{table}[ht]
    \centering
    \makebox[\textwidth][c]{%
    \begin{tabular}{|c|c|c||c|c|c|}
        \hline
        model & $d$ & $n$ & $(\sigma_0,\dots,\sigma_d)$ & $(\delta_0,\dots,\delta_d)$ & $\LOthresh$ \\
        \hline
        $(2)$ & $1$ & $2$ & $(0,1)$ & $(0,1)$ & $0$ \\
        $(2_2)$ & $1$ & $3$ & $(1,2)$ & $(2,2)$ & $1$ \\
        $(2_3)$ & $1$ & $4$ & $(2,3)$ & $(4,3)$ & $1$ \\
        $(2_4)$ & $1$ & $5$ & $(3,4)$ & $(6,4)$ & $1$ \\
        $(2_5)$ & $1$ & $6$ & $(4,5)$ & $(8,5)$ & $1$  \\
        $(2_6)$ & $1$ & $7$ & $(5,6)$ & $(10,6)$ & $1$ \\
        $(3)$ & $2$ & $3$ & $(0,0,1)$ & $(0,0,1)$ & $0$ \\
        $(3_2)$ & $2$ & $6$ & $(1,4,4)$ & $(3,6,4)$ & $2$ \\
        $(3_3)$ & $2$ & $10$ & $(4,12,9)$ & $(12,18,9)$ & $2$ \\
        $(3_4)$ & $2$ & $15$ & $(9,24,16)$ & $(27,36,16)$ & $2$ \\
        $(3_5)$ & $2$ & $21$ & $(16,40,25)$ & $(48,60,25)$ & $2$ \\
        $(3_6)$ & $2$ & $28$ & $(25,60,36)$ & $(75,90,36)$ & $2$ \\
        $(2,2)$ & $2$ & $4$ & $(1,2,2)$ & $(2,2,2)$ & $1$\\
        $(2,2,2)$ & $3$ & $8$ & $(2,9,12,6)$ & $(4,12,12,6)$ & $2$ \\
        $(2,2,2,2)$ & $4$ & $16$ & $(9,44,84,72,24)$ & $(24,64,96,72,24)$ & $3$ \\
        $(2,2,2,2,2)$ & $5$ & $32$ & $(44,265,640,780,480,120)$ & $(128,440,800,840,480,120)$ & $4$ \\
        $(2_2,2)$ & $2$ & $6$ & $(2,5,4)$ & $(4,6,4)$ & $2$ \\ 
        $(2_2,2_2)$ & $2$ & $9$ & $(5,12,8)$ & $(12,16,8)$ & $2$ \\
        $(3,3)$ & $4$ & $9$ &  $(1,4,10,12,6)$ & $(3,6,12,12,6)$ & $3$ \\
        $(3,3,3)$ & $6$ & $27$ & $(10,84,297,564,612,360,90)$ & $(36,162,423,666,648,360,90)$ & $5$ \\
        $(3,3,3,3)$ & $8$ & $81$ & \makecell{$(297,3048,13756,35640,57996,$ \\ $60720,39960,15120,2520)$} & 
        \makecell{$(1269,7020,22896,48384,68796,$ \\ $65880,41040,15120,2520)$} & $7$ \\
        \hline 
    \end{tabular}%
    }
    \caption{For the independence model $((m_1)_{r_1},\dots,(m_k)_{r_k})$ of dimension $d$ in $\C^n$, we record the sectional linear 
    optimization degrees $\sigma_0,\dots,\sigma_d$ of $\MM_{\m,\r}$, the polar degrees $\delta_0,\dots,\delta_d$ of $\overline{\MM_{\m,\r}}$, 
    and the LO threshold of $\MM_{\m,\r}$.}
    \label{tab:data-table}
\end{table}

Section~\ref{sec:independence-models} studies an application of these results to independence models in algebraic statistics \cite{Sul18}. 
The \emph{$(n-1)$-dimensional probability simplex} is the set 
$$\Delta_{n-1}:=\set{(x_1,\dots,x_n)\in\R_{\geq 0}^n\mid \sum_{i=1}^n x_i=1}\subset\R^n.$$
Points in $\Delta_{n-1}$ are probability distributions on a finite set of size $n$: a vector $x\in\Delta_{n-1}$ is the probability 
distribution where event $i$ occurs with probability $x_i$. Suppose there are $k$ independent multinomial 
distributions, where the $i$-th distribution has $m_i\geq 2$ possible outcomes and $r_i\geq 1$ trials. We denote such a distribution 
by $(m_i)_{r_i}$, and omit the subscript when $r_i=1$. Let 
$\MM_{\m,\r}\subset\Delta_{n-1}$ be the \emph{independence model} corresponding to these $k$ independent multinomial distributions, where 
the number of possible states is $n=\prod_{i=1}^k\binom{m_i+r_i-1}{r_i}$. Here we write $\m=(m_1,\dots,m_k)$ and 
$\r=(r_1,\dots,r_k)$. Example~\ref{eg:2_3-degrees} is the independence model with 
$k=1$, $\m=(2)$, and $\r=(3)$. This corresponds to the 
experiment ``flip a coin $3$ times and count the number of heads.'' We identify $\MM_{\m,\r}$ with its Zariski closure in $\C^n$, which has dimension $d=m_1+\cdots+m_k-k$.

Our main result for independence models is Theorem~\ref{thm:sectional-lo-im}, which provides an explicit combinatorial formula for the sectional
LO degrees of independence models. We then compare this formula to a known formula for the 
polar degrees of Segre-Veronese
 varieties. In Table~\ref{tab:data-table},
we record the sectional LO degrees, the polar degrees, and the LO threshold of many different independence models which are computed using said formulas.

In Section~\ref{sec:corollaries}, we prove several combinatorial corollaries of our main results. These results include a  
formula for counting the degree in the individual variables of the hyperdeterminant of format $m_1\times\cdots\times m_k$ 
\cite[Chapter 14]{GKZ94}, as well as a formula for counting the Nash equilibria in a $k$ player game where player $i$ has $m_i$ pure strategies 
\cite{APS26,PS22}.

\section{General Results}
\label{sec:general-results}

In this section, our focus is on general affine varieties, and we study the relationship between the sectional LO degrees of $X$ and the 
polar degrees of $\overline X$. We define the conormal variety, dual variety, polar degrees, and LO gaps, and then prove Theorems~\ref{thm:discr-deg}
and \ref{thm:lo-gaps}.

Let $X\subset\C^n$ be an irreducible affine variety of dimension $d<n$. Let $\overline X\subset\P^n$ denote the projective closure of $X$. Here $\C^n$ has coordinates $x_1,\dots,x_n$, and $x_0$ is the homogenizing coordinate on $\P^n$. 
The \emph{dual space} $\P^{n\vee}$ has coordinates $y_0,\dots,y_n$ and parametrizes hyperplanes in $\P^n$ via the canonical linear form 
$x_0y_0+\cdots+x_ny_n=0$. The \emph{conormal variety of $\overline X$}, denoted $N_{\overline X}$, is the Zariski closure in 
$\P^n\times\P^{n\vee}$ of the set of pairs 
$$\set{(x,H)\mid x\in\Reg(\overline X)\text{ and $H$ is tangent to $\overline X$ at $x$}}\subset\P^n\times\P^{n\vee}.$$ 
The variety $N_{\overline X}$ is irreducible of dimension $n-1$ (see \cite[Chapter 1, proof of Proposition 1.3]{GKZ94}). Let $\pr_2\colon N_{\overline X}\to\P^{n\vee}$ denote
projection onto the second factor. The \emph{dual variety $\overline X^\vee$} is the image of $N_{\overline X}$ under $\pr_2$. 
The \emph{hyperplane at infinity} $H_\infty=\set{x_0=0}\subset\P^n$, which corresponds to the point $p_\infty=[1:0:\cdots:0]$ in 
$\P^{n\vee}$.

In small examples, these objects can be computed using Gr\"obner bases in a computer algebra system. Suppose the radical ideal of the 
projective closure $\overline X$ is $I_{\overline X}=\langle f_1,\dots,f_k\rangle$, where $f_1,\dots,f_k\in\C[x_0,\dots,x_n]$ are 
homogeneous polynomials. We compute $I_{N_{\overline X}}\subset\C[x_0,\dots,x_n,y_0,\dots,y_n]$, the ideal of the conormal variety $N_{\overline X}$, as follows. Let $c$ be the codimension of $\overline X\subset\P^n$. Write ${\rm Jac}$ for the $k\times (n+1)$ Jacobian matrix of $\overline X$, the matrix whose rows are $\nabla f_i(x)$ for $i=1,\dots,k$. The $(k+1)\times (n+1)$ matrix ${\rm AugJac}$ is obtained by stacking the row vector $y$ on top of ${\rm Jac}$. Then the ideal of the conormal variety $N_{\overline X}$ is given by the saturation
\begin{equation*}
  I_{N_{\overline X}}=(I_{\overline X}+I_{c+1}({\rm AugJac})):I_c({\rm Jac})^\infty,
\end{equation*}
where $I_c(M)$ denotes the ideal generated by all $c\times c$ minors of a matrix $M$. The ideal of the dual variety $I_{\overline X^\vee}\subset\C[y_0,\dots,y_n]$ is obtained by eliminating the variables $x_0,\dots,x_n$ from $I_{N_{\overline X}}$. If $I_{\overline X^\vee}$ is principal, its generator is the discriminant $\Delta_{\overline X}$.

\begin{example}\label{eg:2-2}
    We consider the independence model $(2,2)$, so $\m=(2,2)$ and $\r=(1,1)$. This is parametrized by 
    $$(p,q)\mapsto (pq,p(1-q),(1-p)q,(1-p)(1-q)).$$
    Define $X\subset\C^4$ to be the Zariski closure of the image of this parametrization. The ideal of $X$ is $I=\langle g_1,g_2\rangle$, 
    where $g_1=x_1x_4-x_2x_3$ and $g_2=x_1+x_2+x_3+x_4-1.$ The ideal of the projective closure of $\overline X\subset\P^4$ is 
    $\langle x_1x_4-x_2x_3,x_1+x_2+x_3+x_4-x_0\rangle.$ Here $\overline X\subset\P^4$ has codimension $2$, and the ideal $I_{N_{\overline X}}$ is 
    generated by $9$ degree $2$ polynomials and one linear polynomial. The ideal of the dual variety $\overline X^\vee$ is principal and 
    generated by the polynomial
    \begin{equation*}
        \Delta_{\overline X}=(y_1 - y_2 - y_3 + y_4)\cdot y_0 + y_1y_4 - y_2y_3.
    \end{equation*}
    This is the discriminant $\Delta_{\overline X}$. By Theorem~\ref{thm:discr-deg}, the LO degree of $X$ is $1$. By solving the equation $\Delta_{\overline X}=0$ for $y_0$, we obtain 
    the critical value function for the problem of optimizing a generic linear function over $X$.
\end{example}

\begin{proof}[Proof of Theorem~\ref{thm:discr-deg}]
    Fix a linear functional $\ell=\angles{c,x}$ with generic coefficients $c=(c_1,\dots,c_n)\in\C^n$. We exhibit a bijection between 
    the critical points
    of $\ell$ on the regular locus $\Reg(X)$ of $X$ and the roots of the univariate polynomial $\Delta_{\overline X}(y_0)
    :=\Delta_{\overline X}(y_0,c_1,\dots,c_n).$ Since $c$ is generic, the roots of $\Delta_{\overline X}(y_0)$ are distinct.

    Suppose $x^*\in\Reg(X)$ is a critical point of $\ell$. There exists $c_0\in\C$ such that the affine hyperplane 
    $\set{x\in\C^n\mid \angles{c,x}=-c_0}$ is tangent to $X$ at $x^*$. Passing to the projective closure, the hyperplane 
    $\set{x\in\P^n\mid \angles{c,x}=-c_0x_0}$ 
    is tangent to $\overline X$ at $x^*$. Hence $[c_0:c_1:\dots:c_n]$ is a point in the dual variety $\overline X^\vee$ over $\overline X$. 
    By definition, $\Delta_{\overline X}(c_0)=0$. 

    Conversely, let $c_0^*\in\C$ be a root of $\Delta_{\overline X}(y_0)$. Then $[c_0^*:c_1:\dots:c_n]\in\overline X^\vee$. Since $c$ is generic, 
    the hyperplane $H_{y_0^*}=\set{c_0^*x_0+c_1x_1+\cdots+c_nx_n=0}\subset\P^n$ is tangent to $\overline X$ at a smooth point $x^*\in\overline X$, and $H_{c_0^*}\neq H_\infty$.
    By the biduality theorem \cite[Chapter 1, Theorem 1.1]{GKZ94}, there exists a unique point $x^*\in\Reg(\overline X)$ such that $H_{c_0^*}$ is tangent to $\overline X$ at $x^*$, 
    and $x^*\not\in H_\infty$. Dehomogenizing by setting $x_0^*=1$, we see that the hyperplane $\set{x\in\C^n\mid\angles{c,x}=-c_0}\subset\C^n$ is tangent to $X$ at $x^*_{\aff}=(x^*_1,\dots,x^*_n)\in\Reg(X)$, so $x^*_{\aff}$ is a critical point of $\ell$. These two assignments are mutual inverses. 

    If $\overline X^\vee$ is not a hypersurface, then $\Delta_{\overline X}=1$, so the univariate polynomial $\Delta_{\overline X}(y_0)$ has no roots. Hence $\ell$ has no critical 
    points on $\Reg(X)$, so $\LOdeg(X)=0$. Suppose towards contradiction that $\overline X^\vee$ is a hypersurface but $\LOdeg(X)=0$. Then $\Delta_{\overline X}(y_0)$ has no roots, so 
    the discriminant $\Delta_{\overline X}$ does not involve $y_0$. Hence $\overline X^\vee$ is a cone with vertex $p_\infty$. By the biduality theorem, this implies $\overline X\subset 
    H_\infty$, which is impossible.
\end{proof}

The first statement of Theorem~\ref{thm:discr-deg} appears in \cite[Theorem 3.2]{RS10} under the additional assumptions that $X$ is defined 
over $\R$ and that the
 real points of $X$ are 
an irreducible, smooth, compact, real affine variety.

We now define the polar degrees of $\overline X$. The \emph{Chow ring} $A(\P^n\times\P^{n\vee})$ of $\P^n\times\P^{n\vee}$ is isomorphic to 
$\Z[\alpha,\beta]/\langle{\alpha^{n+1},\beta^{n+1}}\rangle$ where $\alpha$ and $\beta$ are the pullbacks of the hyperplane classes of 
$\P^n$ and $\P^{n\vee}$, respectively. Since $N_{\overline X}\subset\P^n\times\P^{n\vee}$ is a closed subvariety of codimension $n+1$, the 
class of $N_{\overline X}$ in the Chow ring is a homogeneous polynomial of degree $n+1$ in $\alpha$ and $\beta$. The \emph{polar degrees} 
$\delta_i(\overline X)$ of $\overline X$ are the coefficients of the class of $N_{\overline X}$:
\begin{equation*}
    [N_{\overline X}]=\sum_{i=0}^{n-1}\delta_i(\overline X)\alpha^{n-i}\beta^{i+1}\in A^{n+1}(\P^n\times\P^{n\vee}).
\end{equation*}
When a Chow ring has a bigrading, we refer to the coefficients of the Chow class of a closed subvariety as its \emph{bidegrees}. So 
the polar degrees are the bidegrees of $N_{\overline X}$. 

Polar degrees have the following geometric interpretation. Let $L_{n-i}\subset\P^n$ and $L_{i+1}\subset\P^{n\vee}$ be generic linear spaces of 
dimension $n-i$ and $i+1$, respectively. Then $[L_{n-i}\times L_{i+1}]=\alpha^{i}\beta^{n-i-1}\in A^{n-1}(\P^n\times\P^{n\vee})$, and the 
degree of the class 
$[N_{\overline X}]\cdot\alpha^i\beta^{n-i-1}$ is $\delta_i(\overline X)$. Since the linear spaces are generic, this means 
$L_{n-i}\times L_{i+1}$ intersects $N_{\overline X}$ transversally, and the intersection consists of $\delta_i(\overline X)$ 
points. In particular, all $\delta_i(\overline X)\geq 0$. 

Let $e$ be the codimension of the dual variety $\overline X^\vee$ in $\P^{n\vee}$. Then $\delta_d(\overline X)$ is the degree of 
$\overline X$ and  
$\delta_{e-1}(\overline X)$ is the degree of $\overline X^\vee$. In particular, if $\overline X^\vee$ is a hypersurface, then 
$\delta_0(\overline X)=\deg(\overline X^\vee)$. Furthermore, $\delta_i(\overline X)=0$ for all $i>d$ and all $i<e-1$. We thus  
consider only the polar degrees for the indices $i=0,1,\dots,d$. 

\begin{example}
    Consider the variety defined in Example~\ref{eg:2-2}. Using \texttt{Macaulay2} \cite{M2}, one can apply the command \texttt{multidegree} 
    to the 
    ideal $I_{N_{\overline X}}$ of the conormal variety to compute the polar degrees. Carrying out this computation shows that the polar degrees
    are $(\delta_0,\delta_1,\delta_2)=(2,2,2)$, which agrees with the entry for the independence model $(2,2)$ in Table~\ref{tab:data-table}.
\end{example}

Let $F=\pr_2^{-1}(p_\infty)$ denote the fiber of $\pr_2$ over the point $p_\infty$ which represents the hyperplane at infinity $H_\infty\subset\P^n$.
\begin{example}
    We continue with the independence model $(2_3)$ introduced in Examples~\ref{eg:2_3-degrees} and \ref{eg:2_3-discr}. To compute the 
    LO threshold of $X$, one specializes the ideal of the 
    conormal variety $I_{N_{\overline X}}$ to the ideal $I_{F}\subset\C[x_0,\dots,x_4]$ of the fiber by specializing $[y_0:\dots:y_4]$ to the point
    $[1:0:0:0:0]$. This ideal has Krull dimension $1$, so the fiber $F$ has dimension $0$. 
    Hence $\LOthresh(X)=1$, which agrees with the entry in Table~\ref{tab:data-table} for the model $(2_3)$.
\end{example}

The proof of Theorem~\ref{thm:lo-gaps} will extend the results found in \cite[Section 6]{MRWW24}. We now introduce some of the concepts used 
in this section.
The \emph{affine conormal variety of $X$}, denoted $T_X^*\C^n$, is the closure in the tangent bundle $T^*\C^n$ of the set 
$$\set{(x,y)\in T^*\C^n\isom\C^n_x\times\C^n_y\mid x\in \Reg(X)\text{ and }y\restr{T_xX}=0}.$$
Here $y=(y_1,\dots,y_n)$ corresponds to the $1$-form $\sum_{i=1}^n y_i dx_i$, and $y\restr{T_xX}=0$ if and only if $x$ is a critical 
point of the linear function $\sum_{i=1}^n y_ix_i$ on $X$. This is equivalent to a level set of $\sum_{i=1}^n y_ix_i$ being tangent to $X$ 
at $x$. Under the compactification $\C^n\times\C^n\subset\P^n\times\P^{n\vee}$, let $\overline{T_X^*\C^n}\subset\P^n\times\P^{n\vee}$ be the closure of
 $T_X^*\C^n$. This is a variety of dimension $n$. By \cite[Theorem 1.4]{MRWW24}, the sectional LO degrees of $X$ equal the bidegrees of 
 $\overline{T_X^*\C^n}$:
\begin{equation}\label{eq:sigma-as-bidegrees}
    [\overline{T_X^*\C^n}]=\sum_{i=0}^n \sigma_i(X)\alpha^{n-i}\beta^i\in A^n(\P^n\times\P^n)\isom\Z[\alpha,\beta]/\langle \alpha^{n+1},\beta^{n+1}
    \rangle.
\end{equation}

If $(x,y)$ are such that $x\in\Reg(X)$ and $x$ is a critical point for $\sum_{i=1}^n y_ix_i$, then $x$ is also a critical point for the linear
 functional $c\cdot\sum_{i=1}^n y_ix_i$ for any nonzero $c\in\C$. Hence we can projectivize the $\C^n_y$ coordinate of $T^*_X\C^n$ to obtain 
$\P(T^*_X\C^n)\subset \C^n_x\times\P^{n-1}.$
Denote its closure in $\P^n\times\P^{n-1}$ by $\overline{\P(T^*_X\C^n)}$. 
Let $\pi_\infty\colon\P^{n\vee}\ratl\P^{n-1}$
denote the rational map given by projection from the point $p_{\infty}$.

\begin{proof}[Proof of Theorem~\ref{thm:lo-gaps}]
    Fix $i=0,1,\dots, d$. Let $L_{n-i}\subset\P^n$ be a generic linear space of dimension $n-i$, and let $L_i\subset\P^{n-1}$ be a generic 
    linear space of dimension $i$. Let $M_{i+1}\subset\P^{n\vee}$ be the cone over $L_i$ with vertex $p_\infty$. That is, $M_{i+1}$ is the
     closure in $\P^{n\vee}$ of the preimage of $L_i$ under the map $\pi_\infty$. Write $W_i=L_{n-i}\times M_{i+1}$. Since $M_{i+1}$ is 
     rationally equivalent to a general linear space of dimension $i+1$ in $\P^{n\vee}$, the intersection product $[N_{\overline X}]\cdot[W_i]$ has degree $\delta_i(\overline X)$.
    By Bertini's theorem, since $L_{n-i} \times L_i$ is generic, it intersects $\P(T_X^*\C^n)$ 
    transversally at exactly $\sigma_i(X)$ points, because $\sigma_i(X)$ are the bidegrees of $\overline{T_X^*\C^n}$ (see 
    \eqref{eq:sigma-as-bidegrees}). By \cite[Proposition 6.1]{MRWW24}, the map $\id \times \pi_\infty$ restricts to a bijection between
    $N_{\overline X} \cap (L_{n-i} \times (M_{i+1}\setminus\set{p_\infty}))$ and $\P(T_X^*\C^n)\cap(L_{n-i}\times L_i)$.
    Hence $W_i$ intersects $N_{\overline X}$ transversally away from $N_{\overline X}\cap(L_{n-i}\times\set{p_\infty})=F\cap(L_{n-i}\times\set{p_\infty})$ at
    exactly $\sigma_i(X)$ reduced isolated points $p_1,\dots,p_{\sigma_i(X)}$.

    We now characterize the intersection over the fiber $F$. The normal bundle of $W_i\subset\P^n\times\P^{n\vee}$ is $\NN=\pr_1^*\OO_{\P^{n}}(1)^{\oplus i}\oplus\pr_2^*\OO_{\P^{n\vee}}(1)^{\oplus(n-i-1)}$. By \cite[Proposition 6.1(a)]{Ful98}, 
    $$[N_{\overline X}]\cdot[W_i]=\set{c(\NN)s(N_{\overline X}\cap W_i,N_{\overline X})}_0\in A_0(N_{\overline X}\cap W_i).$$ 
    By the above discussion, the scheme-theoretic intersection $N_{\overline X}\cap W_i$ decomposes into the disjoint union $N_{\overline X}\cap W_i=\set{p_1,\dots,p_{\sigma_i(X)}}\sqcup Z_i$, where $Z_i$ is supported on the set $F\cap(L_{n-i}\times\set{p_\infty})$. Taking degrees, we see that 
    \begin{equation}\label{eq:segre-mu_i}
    \mu_i(X)=\delta_i(\overline X)-\sigma_i(X)=\deg\set{c(\NN\restr{Z_i})s(Z_i,N_{\overline X})}_0.
    \end{equation}
    Since $\OO_{\P^n}(1)$ and $\OO_{\P^{n\vee}}(1)$ are globally generated, so is $\NN$ (and its restriction to any distinguished variety of $Z_i$). By \cite[Theorem 12.2(a)]{Ful98}, this implies $\mu_i(X)\geq 0$ for all $i$. 

    When $i>d_F$, since $L_{n-i}$ is generic of codimension $i$, $F\cap (L_{n-i}\times\set{p_\infty})$ is empty, so $\mu_i(X)=0$. It remains to show 
    that $\mu_{d_F}(X)>0$. The generic linear space $L_{n-d_F}\times\set{p_\infty}$ meets $F$ transversally in expected dimension $0$, so $F\cap 
    (L_{n-d_F}\times\set{p_\infty})$ consists of $s>0$ points $q_1,\dots,q_s$. Let $q'_j$ be the scheme-theoretic component of $Z_{d_F}$ supported on 
    $q_j$. Since each $q_j$ is a point, the restriction $\NN\restr{q'_j}$ is trivial, so $c(\NN\restr{q'_j})=1$. Hence the contribution of $q'_j$ to \eqref{eq:segre-mu_i} is $\deg(s_0(q_j',N_{\overline X}))$. By \cite[Example 4.3.4]{Ful98}, 
    $$s_0(Z_{d_F},N_{\overline X})=\sum_{j=1}^{s} e(\qq_j)[q_j]\in A_0(Z_{d_F}),$$
    where $e(\qq_j)/(n-1)!$ is the leading coefficient of the Hilbert-Samuel polynomial for the function $t\mapsto\length(R_j/\qq_j^t)$, where $R_j$ 
    is the local ring of $N_{\overline X}$ at $q_j$ with maximal ideal $\mm_j$ and $\qq_j$ is the $\mm_j$-primary ideal of $q'_j$ in $R_j$. Since 
    $q_j\in Z_{d_F}$, $\qq_j$ is a proper ideal, so $\length(R_j/\qq_j^t)>0$ for all $t$. Hence the leading coefficient of the 
    Hilbert-Samuel polynomial is strictly positive, so $e(\qq_j)>0$. Taking degrees gives $\mu_{d_F}(X)=\deg(s_0(Z_{d_F},N_{\overline X}))>0$.

    Statement (c) is \cite[Proposition 6.2]{MRWW24} phrased in terms of LO gaps. 
\end{proof}

\section{Toric Varieties}
\label{sec:toric}

In this section, we prove Theorem~\ref{thm:toric-mixed-volume}, which provides a mixed volume combinatorial formula for the sectional LO degrees 
of toric varieties which satisfy certain hypotheses. We assume the reader is familiar with toric geometry as presented in the textbook 
\cite{Tel26}.

Let $A\in\Z^{d\times n}$ be a $d\times n$ nonnegative integer matrix of rank $d$ with columns $a_1,\dots,a_n\in\Z^d$. The \emph{affine toric 
variety defined by $A$}, denoted $Y_A\subset\C^n$, is the Zariski closure of the image of the monomial map 
\begin{equation*}
    \phi_A\colon(\C^*)^d\to\C^n\quad t\mapsto(t^{a_1},\dots,t^{a_n}).
\end{equation*}
Here $t=(t_1,\dots,t_d)$ are the torus variables and $t^{a_i}=t_1^{a_{1i}}\cdots t_d^{a_{di}}$, where $a_{ij}$ is the $i,j$-th entry of $A$. 
Since $A$ has rank $d$, the affine variety $Y_A$ has dimension $d$. 

The \emph{projective toric variety defined by $A$}, denoted $X_A\subset\P^{n-1}$, is the Zariski closure of the image of the monomial map 
\begin{equation*}
    \Phi_{A}\colon(\C^*)^d\to\P^{n-1}\quad t\mapsto[t^{a_1}:\dots:t^{a_n}].
\end{equation*}

\begin{example}[Hirzebruch surface]\label{eg:hirzebruch-intro}
    Let $0<a\leq b$ be integers, and let $A$ be the $2\times(a+b+2)$ matrix 
    \begin{equation}\label{eq:hirzebruch-matrix}
        A = \begin{bmatrix}
            0 & 0 & \cdots & 0 & 1 & 1 & \cdots & 1 \\
            0 & 1 & \cdots & a & 0 & 1 & \cdots & b
        \end{bmatrix}.
    \end{equation}
    The projective toric variety $X_A$ is known as the projective Hirzebruch surface. Explicitly, $Y_A$ is the Zariski closure in $\C^{a+b+2}$ of the image $(\C^*)^2$ under the map  
    $$\phi_A(t_1,t_2)=(1,t_2,t_2^2,\dots,t_2^a,t_1,t_1t_2,\dots,t_1t_2^b).$$
    We denote the affine variety $Y_A$ by $S(a,b)$. 
\end{example}

We will give a closed form for the sectional LO degrees of $Y_A$, when $A$ is suitably nice, by studying the complex critical points of the following 
constrained optimization problem: 
\begin{equation}\label{eq:optimization-problem-toric}
    \displaystyle\min\limits_{t\in\R^d} \angles{c_0,\phi_{A}(t)}\quad\text{subject to}\quad \angles{c_1,\phi_{0\cup A}(t)}=\cdots=\angles{c_i,
    \phi_{0\cup A}(t)}=0,
\end{equation}
where $c_0\in\R^n$ and $c_1,\dots,c_i\in\R^{n+1}$ are generic coefficient vectors, $0\cup A\in\Z^{d\times(n+1)}$ is the $d\times(n+1)$ matrix 
obtained by adding a column of zeros to the left of $A$, and $\angles{\cdot,\cdot}$ denotes the Euclidean inner product. Here 
$\angles{c_j,\phi_{0\cup A}(t)}$ is the parametrization of a generic affine hyperplane in $\R^n$ via $\phi_A$. Define the Lagrangian by 
\begin{equation}\label{eq:lagrangian}
    \LL(t,\lambda)=\angles{c_0,\phi_A(t)}-\sum_{j=1}^i \lambda_j\angles{c_j,\phi_{0\cup A}(t)}.
\end{equation}
Let $\partial_j:=\pdv{}{t_j}$. Then the critical points of \eqref{eq:optimization-problem-toric} are the solutions to the system of polynomials 
\begin{equation*}
        \left(\angles{c_1,\phi_{0\cup A}(t)}=(c_1)_0 + \sum_{j=1}^n (c_1)_j t^{a_j}, \dots, \angles{c_i,\phi_{0\cup A}(t)},
        \partial_1\LL(t,\lambda), \dots, \partial_d\LL(t,\lambda)\right)=0.
\end{equation*}

To pushforward critical points of \eqref{eq:optimization-problem-toric} to $Y_A$, we need to know the dimension of the generic fiber of 
$\phi_A$. We compute this via the lattice index of $A$. The sublattice of $\Z^d$ generated by $A$ is defined by 
$$\Z A=\set{\sum_{i=1}^n c_ia_i\mid c_i\in\Z}\subset\Z^d.$$
This is a subgroup of the lattice $\Z^d$. If $\rank(A)=d$, then the quotient group $\Z^d/\Z A$ is finite, and its index is called the 
\emph{lattice index of $A$} and is denoted by $[\Z^d\colon\Z A]$.

Under additional conditions, we prove a combinatorial formula for $\sigma_i(Y_A)$. We use a mixed volume formulation developed in \cite{LMR24}. 
Given polytopes $P_1,\dots,P_n\subset\R^n$, the \emph{mixed volume} $MV(P_1,\dots,P_n)$ is the coefficient of $\mu_1\mu_2\cdots\mu_n$ in the 
volume polynomial $\Vol_{\R^n}(\mu_1P_1+\cdots+\mu_nP_n)$, where $P+Q=\set{p+q\mid p\in P,\ q\in Q}$ is the Minkowski sum of polytopes, and $\Vol_{\R^n}$ 
is the standard $n$-dimensional Euclidean volume. For a polynomial $f(t_1,\dots,t_d)=\sum_{j=1}^n c_jt^{b_j}$ with exponent vectors $b_j\in\Z^d$ and coefficients $c_1,\dots,c_n$, the 
\emph{Newton polytope} of $f$, denoted $\Newt(f)$, is the convex hull of the points $b_1,\dots,b_n\in\R^d$. 

\begin{theorem}\label{thm:toric-mixed-volume}
    Let $A=[a_1\ a_2\ \cdots\ a_n]\in\Z^{d\times n}$ be a $d\times n$ nonnegative integer matrix of rank 
    $d$. Write $P=\conv(A)\subset\R^d$ for the convex hull of $A$. Suppose that 
    the following hold. 
    \begin{enumerate}[(a)]
        \item The first column of $A$ is zero, i.e., $a_1=0\in\Z^d$.
        \item $A$ contains all lattice points of $P$, that is, $P\cap\Z^d=\set{a_1,\dots,a_n}$.
        \item The projective toric variety $X_A$ is smooth.
    \end{enumerate}

    Then $[\Z^d:\Z A]\cdot\sigma_i(Y_A)$ is equal to the number of complex critical points of \eqref{eq:optimization-problem-toric}. Moreover, this quantity equals the mixed volume 
    \begin{equation}\label{eq:mixed-volume-toric}
        MV(\underbrace{P\times\set{0^i},\cdots,P\times\set{0^i}}_i,\Newt(\partial_1\phi_A)\times C_i,\dots,\Newt(\partial_d\phi_A)
        \times C_i),
    \end{equation}
    where $ C_i=\conv\set{0,e_1,\dots,e_i}\subset\R^i$ and $e_1,\dots,e_i$ are the standard basis vectors of $\R^i$. Furthermore, all critical points are smooth and lie 
    in the algebraic torus $(\C^*)^n$ of $Y_A$.
\end{theorem}

We now give examples of matrices $A$ which do not satisfy all 3 hypotheses of Theorem~\ref{thm:toric-mixed-volume} and for which the mixed volume formula in \eqref{eq:mixed-volume-toric} does not hold. The sectional LO degrees of the corresponding affine varieties $Y_A$ can be computed numerically using \texttt{HomotopyContinuation.jl} \cite{BT18}. The Newton polytopes and mixed volume in \eqref{eq:mixed-volume-toric} can be computed using the computer algebra system \texttt{OSCAR} \cite{OSCAR}.
\begin{example}\label{eg:toric-hypotheses}
    In each of these examples, we have $d=2$, so the associated toric variety $Y_A$ has dimension $2$.
    \begin{enumerate}[(a)]
        \item Let $A=\begin{bsmallmatrix}1 & 2 & 1\\ 0 & 0 & 1\end{bsmallmatrix}$, so $n=3$. This example satisfies hypotheses (b) and (c), but fails (a). The lattice index $[\Z^d:\Z A]=1$, the sectional LO degrees are $(\sigma_0,\sigma_1,\sigma_2)=(1,1,2)$, and the corresponding mixed volumes given by \eqref{eq:mixed-volume-toric} are $(0,1,1)$. 
        \item Let $A=\begin{bsmallmatrix}0 & 2 & 2 & 0\\ 0 & 0 & 1 & 1\end{bsmallmatrix}$, so $n=4$. Here hypotheses (a) and (c) hold but (b) fails. The lattice index is $2$, the sectional LO degrees are $(\sigma_0,\sigma_1,\sigma_2)=(2,5,4)$, and the corresponding mixed volumes of \eqref{eq:mixed-volume-toric} are $(2,4,4)$. 
        \item Let $A=\begin{bsmallmatrix}0 & 1 & 2 & 1 \\ 0 & 1 & 1 & 2\end{bsmallmatrix}$, so $n=4$. For this matrix, hypotheses (a) and (b) hold but (c) fails. The lattice index is $1$, the sectional LO degrees are $(\sigma_0,\sigma_1,\sigma_2)=(4,4,3)$, and the corresponding mixed volumes of \eqref{eq:mixed-volume-toric} are $(1,6,3)$. 
    \end{enumerate}
\end{example}

\begin{proof}[Proof of Theorem~\ref{thm:toric-mixed-volume}]
    We first show that the number of critical points of \eqref{eq:optimization-problem-toric} equals the mixed
    volume in \eqref{eq:mixed-volume-toric}. We think of $A$ as a point configuration, 
    as 
    the columns of $A$ are the monomial support of the function $\angles{c_j,\phi_{0\cup A}(t)}$ for all $j=1,\dots,i$, which appear in \eqref{eq:optimization-problem-toric}.

    Since the entries of $A$ are nonnegative and $a_1=0$, the polytope $P$ is contained in the nonnegative orthant and has the origin as a 
    vertex. Therefore $\R^d_{\geq 0}$ is a cone in the normal fan of $P$, and $P$ meets every coordinate hyperplane of $\R^d$. Hence the point 
    configuration $A$ is \emph{admissible} in the sense of \cite[Definition 3.1]{LMR24}.

    By \cite[Theorem 11.4.9]{Tel26}, since $A$ contains all lattice points of $P$, the projective toric variety $X_A$ is isomorphic to the 
    abstract toric variety $X_{\Sigma}$ induced by the normal fan $\Sigma$ of the polytope $P$. Hence $X_{\Sigma}$ is projective, which implies 
    $X_{\Sigma}$ is proper. By \cite[Remark 11.4.2]{Tel26}, since $X_{\Sigma}$ is covered by normal affine toric varieties, $X_{\Sigma}$ is 
    normal. Note that trivially the fan $\Sigma$ refines itself, and by the previous paragraph, $\Sigma$ contains the nonnegative orthant 
    $\R^d_{\geq 0}$. Since $X_A$ is smooth, so is $X_{\Sigma}$, so the third condition of \cite[Definition 3.2]{LMR24} holds vacuously. We 
    conclude that the point configuration $A$ is \emph{strongly admissible} in the sense of \cite[Definition 3.4]{LMR24}. 

    Since $a_1=0$, adding the generic coefficient $(c_j)_0$ in \eqref{eq:optimization-problem-toric} preserves the monomial support $A$ and shifts the constant coefficient generically. By \cite[Theorem B]{LMR24}, it follows that the number of critical points of \eqref{eq:optimization-problem-toric} is the mixed volume 
    $$MV(\underbrace{P\times\set{0^i},\cdots,P\times\set{0^i}}_i,\Newt(\partial_1\LL),\dots,\Newt(\partial_d\LL)),$$
    and that all critical points are smooth and lie in the torus. It remains to show that 
    $\Newt(\partial_s\LL)=\Newt(\partial_s\phi_A)\times C_i$ for all $s=1,\dots,d$. This is true by linearity: taking the partial derivative of $\LL$ in 
    \eqref{eq:lagrangian} with respect to $t_s$, we see that 
    $$\partial_s\LL=\angles{c_0,\partial_s\phi_A(t)}-\sum_{j=1}^i \lambda_j\angles{c_j,\partial_s\phi_{0\cup A}(t)}.$$
    Since $a_1=0$, $\partial_s\phi_A(t)$ and $\partial_s\phi_{0\cup A}(t)$ have the same monomial support. We read off that 
    $\Newt(\partial_s\LL)=\Newt(\partial_s\phi_A)\times C_i$.

    We now argue that $[\Z^d:\Z A]\cdot\sigma_i(Y_A)$ equals the number of critical points of \eqref{eq:optimization-problem-toric}. 
    Let $\Crit_i(Y_A)$ be the set of critical points of a generic linear functional on $\C^n$ restricted to the smooth locus of 
    $Y_A\cap H_1\cap\cdots\cap H_i$. We may 
    assume that the linear objective function and the affine hyperplanes $H_1,\dots,H_i$ are defined over $\R$. Then $\Crit_i(Y_A)$ is a finite set of $\sigma_i(Y_A)$ points. Since the linear functional and the 
    hyperplanes 
    are chosen generically, $\Crit_i(Y_A)$ does not intersect the toric boundary of $Y_A$ nor the singular locus of $Y_A$, which are both proper 
    algebraic subvarieties of $Y_A$. When $t\in(\C^*)^d$, the rank of the Jacobian of $\phi_A(t)$ is the rank of $A\diag(t^{a_1},
    \dots,t^{a_n})$, which is $d$ \cite[Proposition 1.2.20]{Tel26}.
    Therefore the critical points of \eqref{eq:optimization-problem-toric}, which all lie in the torus $(\C^*)^d$, push forward along $\phi_A$ to exactly $\Crit_i(Y_A)$. By 
    \cite[Corollary 1.2.14]{Tel26}, the map $\phi_A(t)$ is $[\Z^d\colon\Z A]$-to-one when $t\in(\C^*)^d$. Hence every fiber of $\phi_A$ over $\Crit_i(Y_A)$ has 
    cardinality $[\Z^d\colon\Z A]$.
\end{proof}

\begin{example}\label{eg:hirzebruch-sectional-LO}
    We continue with the Hirzebruch surface $S(a,b)$ from Example~\ref{eg:hirzebruch-intro}. We see that the matrix $A$ defined in 
    \eqref{eq:hirzebruch-matrix} satisfies the hypotheses of Theorem~\ref{thm:toric-mixed-volume}. Since $A$ has $(1,0)$ and $(0,1)$ as column vectors, $\Z 
    A=\Z^2$, so the lattice index of $A$ is $1$. Let $P(a,b)\subset\R^2$ be the convex hull of 
    $A$. Then $\Newt(\partial_1\phi_A)=\set{0}\times[0,b]$ and $\Newt(\partial_2\phi_A)=P(a-1,b-1)$. Since the lattice index 
    $[\Z^d\colon\Z A]=1$, by 
    Theorem~\ref{thm:toric-mixed-volume}, for $i=0,1,2$, the $i$-th sectional LO degree $\sigma_i(S(a,b))$ is the mixed volume 
    $$MV(\underbrace{P(a,b)\times\set{0^i},\dots,P(a,b)\times\set{0^i}}_i,\set{0}\times[0,b]\times C_i,P(a-1,b-1)\times C_i).$$
    A calculation shows that $\sigma_0(S(a,b))=b$, $\sigma_1(S(a,b))=a+2b-1$, and $\sigma_2(S(a,b))=a+b$.
\end{example}

To apply Theorem~\ref{thm:lo-gaps} to the affine variety $Y_A$, we compute the polar degrees of the projective closure of $Y_A$. 

\begin{proposition}\label{prop:toric-projective-closure}
    Suppose that $a_1=0\in\Z^d$. Then $i$-th polar degree of the projective closure of $Y_A$ equals $\delta_i(X_A)$, the $i$-th polar degree of 
    the projective toric variety $X_A\subset\P^{n-1}$. 

    Furthermore, the defining polynomial of the projective dual variety of $\overline{Y_A}$ is given by 
    $$\Delta_A(y_0+y_1,y_2,\dots,y_n),$$ 
    where $\Delta_A$ is the $A$-discriminant, the defining polynomial of the projective dual variety of $X_A$.
\end{proposition}
\begin{proof}
    By \cite[Exercise 3.2.2]{Tel26}, the projective closure of the affine variety $Y_A\subset\C^n$ is the projective variety 
    $X_{0\cup A}\subset\P^n$. Since $a_1=0$, the first two columns of $0\cup A$ are 
    equal. We see that $X_{0\cup A}$ is the embedding of $X_A$ into the hyperplane $x_0=x_1$ in $\P^n$. Hence their polar degrees are equal. 
    Furthermore, a hyperplane $H\in\P^{n\vee}$ with defining equation $y_0x_0+\cdots+y_nx_n=0$ is tangent to $X_{0\cup A}$ if and only if the 
    restriction of $H$ to the hyperplane $x_0=x_1$ is tangent to $X_A$. By definition of the $A$-discriminant $\Delta_A$, this is equivalent to 
    $\Delta_A(y_0+y_1,y_2,\dots,y_n)=0$. Hence $\Delta_{\overline{Y_A}}(y_0,\dots,y_n)=\Delta_A(y_0+y_1,y_2,\dots,y_n)$.
\end{proof}

By Theorems~\ref{thm:discr-deg} and \ref{thm:lo-gaps}, Proposition~\ref{prop:toric-projective-closure} implies that the LO gap $\mu_0(Y_A)$ is equal to the degree of the $A$-discriminant $\Delta_A$ minus the degree of $y_0$ in $\Delta_A(y_0+y_1,y_2,\dots,y_n)$. 
The latter is equal to the degree of $\Delta_A(y_1,\dots,y_n)$ in the variable $y_1$. 

\begin{example}
    We continue Example~\ref{eg:hirzebruch-sectional-LO}. By Proposition~\ref{prop:toric-projective-closure}, the polar degrees of the 
    projective 
    closure $\overline{S(a,b)}$ of $S(a,b)$ are the polar degrees of the projective variety $X_A$ where $A$ is as in 
    \eqref{eq:hirzebruch-matrix}. This $X_A$ is the projective Hirzebruch surface. By \cite[Corollary 2.8]{DHMN24}, $\delta_0(\overline{S(a,b)})=\delta_2(\overline{S(a,b)})=a+b$ and $\delta_1(\overline{S(a,b)})=2(a+b-1)$.
    By Theorem~\ref{thm:lo-gaps}, the LO gaps of $S(a,b)$ are $\mu_0(S(a,b))=a$, $\mu_1(S(a,b))=a-1$, and $\mu_2(S(a,b))=0$. 
    Hence $\LOthresh(S(a,b))=2$ if $a>1$ and $\LOthresh(S(a,b))=1$ if $a=1$. 
    By \cite[Chapter 3, Example 3.6]{GKZ94}, the $A$-discriminant $\Delta_A$ here equals the \emph{resultant} of two univariate polynomials 
    $f$ and $g$ of degrees $a$ and $b$, respectively. This polynomial in the coefficients of $f$ and $g$ vanishes if and only if $f$ and $g$ have a common root. 
\end{example}

\section{Parametric Varieties}
\label{sec:parametric}

We now generalize the results in Section~\ref{sec:toric} to certain affine varieties which admit a parametrization by real polynomials. Suppose that 
$X\subset\C^n$ is a parametric variety of dimension $d$. That is, there exist polynomials $g_1,\dots,g_n\in\R[t_1,\dots,t_d]$ 
such that $X$ is the Zariski closure of the image of $\C^d$ under the map 
$$\psi\colon\C^d\to\C^n;\quad t\mapsto (g_1(t),\dots,g_n(t)).$$
Then $X$ is irreducible. 
Consider the constrained optimization problem 
\begin{equation}\label{eq:optimization-problem-poly}
    \displaystyle\min\limits_{t\in\R^d} \angles{c_0,\psi(t)}\quad\text{subject to}\quad \langle c_1,\tilde \psi(t)\rangle=\cdots=\langle c_i,
    \tilde \psi(t)\rangle=0,
\end{equation}
where $c_0\in\R^n$ and $c_1,\dots,c_i\in\R^{n+1}$ are generic coefficients, and $\tilde\psi\colon\R^d\to\R^{n+1}$ is defined by $t\mapsto(1,\psi
(t))$. The Lagrangian of \eqref{eq:optimization-problem-poly} is 
\begin{equation*}
    \LL(t,\lambda)=\langle c_0,\psi(t)\rangle-\sum_{j=1}^i \lambda_j\langle c_j,\tilde\psi(t)\rangle. 
\end{equation*}
The critical points of \eqref{eq:optimization-problem-poly} are the solutions to the system of polynomials 
\begin{equation}\label{eq:param-sectional-sys-poly}
    \left(\langle c_1,\tilde\psi(t)\rangle =(c_1)_0 + \sum_{j=1}^n (c_1)_j g_j(t), \dots,\langle c_i,\tilde \psi(t)\rangle,\partial_1\LL(t,
    \lambda), \dots, \partial_d\LL(t,\lambda)\right)=0.
\end{equation}

We now generalize Theorem~\ref{thm:toric-mixed-volume} to the polynomial parametrization case.
Let $A$ be the $d\times N$ monomial support matrix of the parametrization. That is, the set of monomials $\set{t^{a_1},\dots,t^{a_N}}$ is 
precisely the set of monomials appearing in the polynomials $g_1,\dots,g_n$. For any linear combination of the polynomials defining $\psi$, by
expanding into the monomial basis and gathering coefficients, we define a linear map on the coefficients. To be precise, for any 
$\alpha\in\R^n$, 
we have 
$$\sum_{i=1}^n\alpha_ig_i(t)=\sum_{j=1}^N\beta_jt^{a_j}$$
for some $\beta\in\R^N$. Here $\beta=\Psi\alpha$ for some matrix $\Psi\in\R^{N\times n}$. Then $g_i=\sum_{j=1}^N \Psi_{j,i}t^{a_j}$ for all 
$i=1,\dots,n$, so $\psi(t)=\Psi^T\phi_A(t)$.

\begin{theorem}\label{thm:polynomial-case}
    Following the notation introduced above, suppose $N=n$ and the matrix $\Psi$ has full rank $n$. Assume $A$ satisfies the hypotheses of 
    Theorem~\ref{thm:toric-mixed-volume}. 
    Write $P=\conv(A)\subset\R^d$ for the convex hull of the columns of $A$, viewed as points in $\Z^d$.
    Then $[\Z^d:\Z A]\cdot\sigma_i(X)$ is equal to the number of critical points of \eqref{eq:optimization-problem-poly}. Moreover, this quantity equals the mixed volume 
    \begin{equation}\label{eq:mixed-volume}
        MV(\underbrace{P\times\set{0^i},\cdots,P\times\set{0^i}}_i,\Newt(\partial_1\phi_A)\times C_i,\dots,
        \Newt(\partial_d\phi_A)\times C_i).
    \end{equation}
    All critical points are smooth and lie in the algebraic torus $(\C^*)^d$.
\end{theorem}

\begin{example}\label{eg:2_3-param}
    We continue Example~\ref{eg:2_3-degrees} from the introduction. Here $d=1$ and $n=4$, and $\psi$ is given in \eqref{eq:coin-flip-param}. 
    The curve $X\subset\C^4$ is the closure of the image of $\psi$. The monomials appearing in this parametrization are $1,t,t^2,t^3$, so 
    $A=\begin{bmatrix}0 & 1 & 2 & 3\end{bmatrix}$, a $1\times4$ matrix which satisfies the hypotheses of Theorem~\ref{thm:toric-mixed-volume}. 
    Then
    $$\Psi = \begin{bmatrix}
        0 & 0 & 0 & 1 \\
        0 & 0 & 3 & -3 \\
        0 & 3 & -6 & 3 \\
        1 & -3 & 3 & -1
    \end{bmatrix}.$$
    This matrix has full rank. The monomial map $\phi_A(t)=(1,t,t^2,t^3)$, so $P=\conv(A)=[0,3]\subset\R$, and the Newton polytope of 
    the gradient 
    of $\phi_A$ is $\Newt(\partial_1\phi_A)=[0,2]\subset\R$. The lattice index $[\Z^d\colon\Z A]=1$. So by Theorem~\ref{thm:polynomial-case}, 
    the 
    LO degree $\sigma_0(X)$ is the mixed volume of the interval $[0,2]$, which is $2$. And $\sigma_1(X)$ is the mixed volume of the polygons 
    $K_1=[0,3]\times\set{0}$ and $K_2=[0,2]\times[0,1]$. By definition, this is the coefficient of $\lambda_1\lambda_2$ in the expression for 
    the area of the polygon $\lambda_1K_1+\lambda_2K_2$. A calculation shows that this mixed volume equals $3$, so $\sigma_1(X)=3$. This agrees 
    with our computations in Example~\ref{eg:2_3-degrees}.
\end{example}

The following lemma is used to prove Theorem~\ref{thm:polynomial-case}.

\begin{lemma}\label{lem:generic-poly-to-mono}
    Assume $N=n$ and $\Psi$ has full rank $n$. 
    \begin{enumerate}[(a)]
        \item A property $\PP$ holds for generic scalars $\alpha\in\C^n$ if and only if $\PP$ holds for a generic choice of monomial 
        coefficients 
        $\beta\in\C^n$.
        \item The parametrization $\psi$ is generically $p$-to-$1$ if and only if the monomial map $\phi_A$ is generically $p$-to-$1$.
    \end{enumerate}
\end{lemma}
\begin{proof}
    Let $\PP$ be a property which holds for a generic choice of monomial coefficients $\beta$. By \cite[Remark 2.1]{LMR24}, this means there 
    exists a nonempty Zariski open set $U\subset\C^N$ such that every polynomial with support $A$ and monomial coefficients given by a point in $U$ 
    satisfies $\PP$. We abuse notation and write $\Psi$ for the linear map $\alpha\mapsto\Psi\alpha$. The map $\Psi$ is 
    continuous in the Zariski topology, so $\Psi^{-1}(U)\subset\C^n$ is a Zariski open set. Since $\Psi$ is surjective, $\Psi^{-1}(U)$ is 
    nonempty. So for any $\alpha\in\Psi^{-1}(U)$, the polynomial $\sum_{i=1}^n\alpha_ig_i(t)$ equals the polynomial $\sum_{j=1}^n\beta_jt^{a_j}$ 
    with coefficients $\beta=\Psi(\alpha)$. Since $\beta\in U$, this polynomial satisfies $\PP$. The converse holds by applying this argument to 
    the matrix $\Psi^{-1}$.

    Suppose $\phi_A(t)$ is generically $p$-to-one. Recall that $\psi(t)=\Psi^T\phi_A(t)$. The matrix $\Psi^T$ has full rank, so for all 
    $x\in\im(\psi)$, the equation $\Psi^T\phi_A(t)=x$, a 
    linear equation in $t^{a_1},\dots,t^{a_n}$, has a unique solution $\phi_A(t)=w_x$. Hence we have an equality of fibers $\psi^{-1}(x)=
    \phi_A^{-1}(w_x)$. By hypothesis, there exists a nonempty Zariski open $U\subset\C^n$ intersecting $\im(\phi_A)$ such that for all $w\in\im
    (\phi_A)\cap U$, the cardinality of the fiber $\phi_A^{-1}(w)$ is $p$. Since multiplication by $\Psi^T$ is injective, the set $V=
    \set{\Psi^Tw\mid w\in U}\subset\C^n$ is isomorphic to $U$; in particular, $V$ is a nonempty Zariski open which intersects $\im(\psi)$. Let 
    $y\in V\cap\im(\psi)$, so $\Psi^Tw_y=y$ for a unique $w_y\in U$. Since $y\in\im(\psi)$, there exists a point $t_0\in\C^d$ such that $\psi(t_0)=y$. Hence 
    $\Psi^T\phi_A(t_0)=y$, so by uniqueness, $\phi_A(t_0)=w_y$, so $w_y\in\im(\phi_A)$. Hence $|\psi^{-1}(y)|=|\phi_A^{-1}(w_y)|=p$. Since this 
    argument holds for all $y\in V$, the map $\psi$ is generically $p$-to-$1$. The converse is similar.
\end{proof}

\begin{proof}[Proof of Theorem~\ref{thm:polynomial-case}]
    By Lemma~\ref{lem:generic-poly-to-mono}(a), even though the polynomials in 
    \eqref{eq:param-sectional-sys-poly} do not have a unique generic coefficient on every monomial, the system of equations defining the 
    critical 
    points of \eqref{eq:optimization-problem-poly} is still a system of generic sparse polynomials in the sense of \cite[Remark 2.1]{LMR24}. 
    Since $a_1=0$ is assumed to be a column of $A$, adding a generic constant $(c_j)_0$ to $\langle c_j,\psi(t)\rangle$ in 
    \eqref{eq:optimization-problem-poly} shifts the constant coefficient generically and preserves the monomial support $A$. Hence 
    Theorem~\ref{thm:toric-mixed-volume} implies that the number of critical points of \eqref{eq:optimization-problem-poly} equals the mixed volume in \eqref{eq:mixed-volume}, and all critical points are smooth and lie in $(\C^*)^d$.

    We now argue that $[\Z^d:\Z A]\cdot\sigma_i(X)$ equals the number of critical points of \eqref{eq:optimization-problem-poly}. As in the proof of Theorem~\ref{thm:toric-mixed-volume}, let $\Crit_i(X)$ be the set of critical points of a generic linear functional on $\C^n$ restricted to the smooth locus of 
    $X\cap H_1\cap\cdots\cap H_i$, which consists of $\sigma_i(X)$ points. We may assume the objective function and the hyperplanes are defined over $\R$. Since $\psi(t)=\Psi^T\phi_A(t)$, the rank of the Jacobian of $\psi$ 
    equals the rank of the Jacobian of $\phi_A$, which is $\rank(A)=d$. Hence $\psi$ is full rank on $(\C^*)^d$. As we've seen, the monomial map $\phi_A(t)$ is $[\Z^d\colon\Z A]$-to-one over $(\C^*)^d$ \cite[Corollary 1.2.14]{Tel26}, hence so is $\psi$ by 
    Lemma~\ref{lem:generic-poly-to-mono}(b). Since the critical points of \eqref{eq:optimization-problem-poly} lie in the torus, they pushforward along $\psi$ to the locus $\Crit_i(X)$, and each fiber has cardinality $[\Z^d:\Z A]$. 
\end{proof}

\section{Independence Models}
\label{sec:independence-models}

We now apply the results in Section~\ref{sec:parametric} to derive a combinatorial formula for the sectional linear optimization degrees of independence models in algebraic 
statistics. Here we follow the same conventions used in \cite{CJM+21}. We then compare this 
formula to a known formula for the polar degrees of Segre-Veronese varieties. 

As in Section~\ref{sec:intro}, we denote by $(m)_r$ a multinomial distribution with $m$ possible outcomes and 
$r$ trials. We omit the subscript if $r=1$. For $\m=(m_1,\dots,m_k)\in\N^k$ with each $m_i\geq 2$ and $\r=
(r_1,\dots,r_k)\in\N^k$, we define the independence model $\MM_{\m,\r}$ whose elements are the joint 
probability distributions of the $k$ independent multinomial distributions $(m_1)_{r_1},\dots,(m_k)_{r_k}$. Here 
$\MM_{\m,\r}$ is contained in the $(n-1)$-dimensional probability simplex $\Delta_{n-1}\subset\R^n$, where the 
number of states of the model is $n=\prod_{i=1}^k\binom{m_i+r_i-1}{r_i}$. To study independence models using 
algebraic geometry, we identify $\MM_{\m,\r}$ with its complex Zariski closure in $\C^n$. The dimension 
of $\MM_{\m,\r}$ is $d=|\m|-k$, where $|\m|:=m_1+\cdots+m_k$. To simplify certain notation, we write $\l=(l_1,\dots,l_k)$ 
where each $l_i=m_i-1$, and $|\l|=l_1+\cdots+l_k$. 

\begin{example}[$2_2,2$]\label{eg:2_2-2}
    Let $\m=(2,2)$ and $\r=(2,1)$. Then $\MM_{\m,\r}$ models $3$ binary random variables where the first two are identically 
    distributed. This model is parametrized by the map
    \begin{equation}\label{eq:2_2-2-param}
      \psi(s,t)=(s^2t,2s(1-s)t,(1-s)^2t,s^2(1-t),2s(1-s)(1-t),(1-s)^2(1-t)).  
    \end{equation}
    The variety parametrized by $\psi$ is isomorphic to the Hirzebruch surface from Example~\ref{eg:hirzebruch-intro} with $a=b=2$.
\end{example}

\begin{theorem}\label{thm:sectional-lo-im}
    For $i=0,1,\dots,|\l|$, the $i$-th sectional linear optimization degree of the independence model 
    $\MM_{\m,\r}$ is 
    \begin{equation}\label{eq:im-sectional-lo}
        \sigma_i(\MM_{\m,\r})=\sum_{j=0}^{|\l|-i}(-1)^j\binom{|\l|-j}{i}\sum_{\substack{\bgamma=(\gamma_s) \\ 0\leq \gamma_s\leq l_s \\ 
        |\bgamma|=j}}\binom{|\l|-j}{\l-\bgamma}\prod_{s=1}^k\binom{l_s}{\gamma_s}r_s^{l_s-\gamma_s},
    \end{equation}
    where $\binom{|\l|-j}{\l-\bgamma}$ is the multinomial coefficient $\binom{|\l|-j}{l_1-\gamma_1,\dots,l_k-\gamma_k},$ and $|\bgamma|=\gamma_1+\cdots+\gamma_k$.
\end{theorem}

To apply the results of Section~\ref{sec:parametric} to these independence models, we must first exhibit a parametrization of them by 
polynomials as seen in Examples~\ref{eg:2_3-degrees} and \ref{eg:2_2-2}. This parametrization is immediate from their interpretations as 
probability distributions. 
Indeed, the parametrization is given by the map 
\begin{equation}\label{eq:indepedence-model-param}
    \psi_{\m,\r}\colon \C^{l_1}\times\cdots\times\C^{l_k}\to\C^n;\quad\prod_{i=1}^k (x_{i,1},\dots,x_{i,l_i})\mapsto\left(g_{\bbeta}(x)
    \right)_{\bbeta\in\BB_{\m,\r}}
\end{equation}
where $\BB_{\m,\r}=\BB_{m_1,r_1}\times\cdots\times\BB_{m_k,r_k}$, each 
$$\BB_{m_i,r_i}=\set{\bbeta_i=(\beta_{i,1},\dots,\beta_{i,m_i})\in\Z^{m_i}_{\geq 0}\mid |\bbeta_i|:=\beta_{i,1}+\cdots+\beta_{i,m_i}=r_i},$$
the coordinate polynomials 
\begin{equation*}
    g_{\bbeta}(x)=\prod_{i=1}^k\binom{r_i}{\bbeta_i}x_{i,1}^{\beta_{i,1}}\cdots x_{i,l_i}^{\beta_{i,l_i}}\left(1-\sum_{j=1}^{l_i}x_{i,j}
    \right)^{\beta_{i,m_i}},
\end{equation*}
and $\binom{r_i}{\bbeta_i}=\binom{r_i}{\beta_{i,1},\dots,\beta_{i,m_i}}$ is a multinomial coefficient.

\begin{example}
    Continuing Example~\ref{eg:2_2-2} where $\m=(2,2)$ and $\r=(2,1)$, we see that \eqref{eq:2_2-2-param} is the map $\psi_{\m,\r}$, where 
    $k=2$, $\l=(1,1)$, $\BB_{2,2}=\set{(2,0),(1,1),(0,2)}$, $\BB_{2,1}=\set{(1,0),(0,1)}$, and we wrote $(s,t)=(x_{1,1},x_{2,1})$. 
\end{example}

We now study the polar degrees of the projective closure of an independence model. The 
\emph{Segre-Veronese variety} 
$\VV_{\m,\r}\subset\P^{n-1}$ is the image of the embedding 
$$\P^{m_1-1}\times\cdots\times\P^{m_k-1}\hookrightarrow\P^{n-1}$$
given by the complete linear system corresponding to $\mathcal O(r_1,\dots,r_k)$. This embedding is given by first applying the degree $r_i$
Veronese embedding $\P^{m_i-1}\hookrightarrow\P^{\binom{m_i+r_i-1}{r_i}-1}$, and then applying the Segre embedding to the $k$ factors. When all 
$r_i=1$, $\VV_{\m,\r}$ is a Segre variety. When $k=1$, $\VV_{\m,\r}$ is a Veronese variety.

Let $\set{p_{\bbeta}}_{\bbeta\in\BB_{\m,\r}}$ be coordinates on $\C^n$, and let $[p_0:p_{\bbeta}]$ be homogeneous coordinates on $\P^n$. The 
independence model $\MM_{\m,\r}\subset\C^n$ satisfies the constraint $\sum_{\bbeta}p_{\bbeta}=1$, so the projective closure $\overline\MM_{\m,\r}
\subset\P^{n}$ lies inside the hyperplane $H=\set{\sum_{\bbeta}p_{\bbeta}-p_0=0}\isom\P^{n-1}$. Inside $H$, the projective closure 
$\overline{\MM_{\m,\r}}$ is projectively equivalent to the Segre-Veronese variety $\VV_{\m,\r}\subset\P^{n-1}$. The projective equivalence is 
given by diagonal rescaling by the multinomial coefficients $\binom{\r}{\bbeta}=\prod_{i=1}^k\binom{r_i}{\bbeta_i}$. Since polar degrees are 
invariant under projective automorphisms and linear embeddings, the polar degrees of $\overline{\MM_{\m,\r}}$ coincide with those of 
$\VV_{\m,\r}$. A formula for the latter appears in the doctoral thesis \cite[Chapter 5]{Sod20} and is published as \cite[Proposition 6.7]{KMQS25}. This implies the following. 
\begin{theorem}[\protect{\cite[Proposition 6.7]{KMQS25}}]\label{thm:segre-veronese-polar-degree-formula}
For $i=0,1,\dots,|\l|$, the $i$-th polar degree of the projective closure of the independence model $\MM_{\m,\r}$ is 
\begin{equation}\label{eq:segre-veronese-polar}
\delta_i(\overline{\MM_{\m,\r}})=\delta_i(\VV_{\m,\r})=\sum_{j=0}^{|\l|-i}(-1)^j\binom{|\l|-j+1}{i+1}
\sum_{\substack{\bgamma=(\gamma_s) \\ 0\leq \gamma_s\leq l_s \\ 
|\bgamma|=j}}\binom{|\l|-j}{\l-\bgamma}\prod_{s=1}^k\binom{l_s+1}{\gamma_s}r_s^{l_s-\gamma_s}.
\end{equation}
\end{theorem}
Furthermore, the discriminants of $\overline{\MM_{\m,\r}}$ and $\VV_{\m,\r}$ are related via this linear embedding and diagonal rescaling. 
The discriminant $\Delta_{\overline{\MM_{\m,\r}}}$ is a polynomial in the homogeneous coordinates $\{y_\bbeta\}$ (where $\bbeta\in\BB_{\m,\r}$) 
on 
$\P^{n-1}$, and $y_0$ is the homogenizing coordinate on $\P^n$. After substituting $z_\bbeta=\binom{\r}{\bbeta}(y_0+y_\bbeta)$ into the discriminant 
$\Delta_{\VV_{\m,\r}}(z_\bbeta)$, the discriminants are equal: 
\begin{equation}\label{eq:discrim-sub}
    \Delta_{\overline{\MM_{\m,\r}}}(y_0,y_\bbeta)=\Delta_{\VV_{\m,\r}}\left(\binom{\r}{\bbeta}(y_0+y_\bbeta)\right).
\end{equation}

Observe that the formulas in \eqref{eq:segre-veronese-polar} and \eqref{eq:im-sectional-lo} differ only in two 
binomial coefficients. By Theorem~\ref{thm:lo-gaps}, a formula for 
the LO gaps $\mu_i(\MM_{\m,\r})$ is given by subtracting the expression in \eqref{eq:im-sectional-lo} from 
the expression in \eqref{eq:segre-veronese-polar}. We use this technique to derive the following results. 

\begin{corollary}\label{coro:veronese}
    Let $m\geq 2$ and $r\geq 1$ be integers. For $i=0,1,\dots,m-1$, the $i$-th sectional LO degree and $i$-th polar degree of the independence model
    $\MM_{(m),(r)}$ are given by 
    \begin{equation*}
        \sigma_i(\MM_{(m),(r)})=\binom{m-1}{i}r^i(r-1)^{m-1-i}
    \end{equation*}
    and 
    \begin{equation*}
        \delta_i(\overline{\MM_{(m),(r)}})=\binom{m}{i+1}r^i(r-1)^{m-1-i}.
    \end{equation*}
    Then $\mu_{m-2}(\MM_{(m),(r)})=r^{m-2}(r-1)$, so $\LOthresh(\MM_{(m),(r)})=m-1$ if $r\geq2$, and $0$ if $r=1$. 
\end{corollary}

\begin{corollary}
    Let $k\geq 2$, $\vec2=(2,\dots,2),\vec1=(1,\dots,1)\in\Z^k$. For $i=0,1,\dots,k$, the $i$-th sectional LO degree and $i$-th polar degree of the \emph{$k$-bit independence model} $\MM_k:=\MM_{\vec2,\vec1}$ are given by 
    \begin{equation}\label{eq:k-bit-sigmas}
        \sigma_i(\MM_k)=k!\sum_{j=0}^{k-i}\frac{(-1)^j}{j!}\binom{k-j}{i}
    \end{equation}
    and 
    \begin{equation}\label{eq:k-bit-deltas}
        \delta_i(\overline{\MM_k})=k!\sum_{j=0}^{k-i}\frac{(-1)^j}{j!}\binom{k-j+1}{i+1}2^j.
    \end{equation}
    Then $\mu_{k-1}(\MM_k)=0$ and $\mu_{k-2}(\MM_k)=\frac{1}{2}k!$, so $\LOthresh(\MM_k)=k-1$.
\end{corollary}

The following lemma shows that Theorem~\ref{thm:polynomial-case} can be applied to the independence models.
\begin{lemma}\label{lem:independence-model-is-nice}
    The parametrization $\psi_{\m,\r}$ in \eqref{eq:indepedence-model-param} of the independence model is one-to-one and satisfies the 
    hypotheses of Theorem~\ref{thm:polynomial-case}. Furthermore, the Newton polytope of $\psi_{\m,\r}$ is 
    \begin{equation}\label{eq:polytope-P}
         C^{\l,\r} := r_1 C_{l_1}\times\cdots\times r_k C_{l_k}.
    \end{equation}
    For each $s=1,\dots,k$ and each $j_s=1,\dots,l_s$, the Newton polytope of the partial derivative $\partial_{s,j_s}\psi_{\m,\r}=\pdv{}{x_{s,j_s}}\psi_{\m,\r}$ is
    \begin{equation}\label{eq:polytope-derivs}
         C^{\l,\r}_s := \left(\prod_{j=1}^{s-1}r_j  C_{l_j}\right)\times (r_s-1) C_{l_s}\times\left(\prod_{j=s+1}^{k}
        r_j  C_{l_j}\right).
    \end{equation}
\end{lemma}
\begin{proof}
    The coordinate functions are indexed by the set $\BB_{\m,\r}$. The set of monomials appearing in 
    $\{g_{\bbeta}\}$ (where $\bbeta\in\BB_{\m,\r}$) is the set of all products of monomials $q_1\cdots q_k$, where $q_i$ is a monomial in the variables 
    $x_{i,1},\dots,x_{i,l_i}$ of degree at most $r_i$. There are $n=\prod_{i=1}^k\binom{m_i+r_i-1}{r_i}$ such monomials. The statement about the forms of the 
    Newton polytopes in \eqref{eq:polytope-P} and \eqref{eq:polytope-derivs} follow immediately from this observation. 

    For each $i=1,\dots,k$, order the elements in $\BB_{m_i,r_i}$, viewed as exponents of monomials, using lex order, and then define an order 
    on $\BB_{\m,\r}$ by the product order of these lex orders. Similarly, for each $i$, order the monomials in $x_{i,1},\dots,
    x_{i,l_i}$ using lex order with $x_{i,1}>x_{i,2}>\cdots>x_{i,l_i}$, and then define the product order on the set of monomials in the 
    variables $x_{1,1},\dots,x_{1,l_1},\dots,x_{k,l_k}$. With respect to these orders, the matrix $\Psi$ is an $n\times n$ lower triangular 
    matrix with the multinomial coefficients $\binom{r_i}{\bbeta_i}$ on the main diagonal. In particular, $\Psi$ is full rank. Let $d=|\l|$. 
    Then the matrix $A$ is the $d\times n$ matrix whose columns are the lattice points of the polytope $ C^{\l,\r}$. The origin is one of 
    these lattice points, so $A$ contains an all zero column, which we may assume is the first column of $A$. And the standard basis vectors are 
    also among these lattice points, so $A$ has full rank, and the lattice index of $A$ is $1$. The projective toric variety $X_A$ is 
    isomorphic to $\P^{l_1}\times\cdots\times\P^{l_k}$, which is smooth. 
\end{proof}

\begin{proof}[Proof of Theorem~\ref{thm:sectional-lo-im}]\label{proof:section-lo-im}
    By Theorem~\ref{thm:polynomial-case} and Lemma~\ref{lem:independence-model-is-nice}, $\sigma_i(\MM_{\m,\r})$ is equal to the mixed volume 
    in \eqref{eq:mixed-volume} where $P= C^{\l,\r}$ from \eqref{eq:polytope-P} and $\Newt(\partial_{s,j_s}\phi_A)= C^{\l,\r}_s$ from 
    \eqref{eq:polytope-derivs}. We write $\hat C^{\l,\r}=C^{\l,\r}\times\set{0^i}$ and $\hat C^{\l,\r}_s=C^{\l,\r}_s\times C_i$, which are polytopes in $\R^{|\l|+i}$. 
    
    The product of $q=\frac{1}{i!l_1!\cdots l_k!}$ and the mixed volume in \eqref{eq:mixed-volume} equals the coefficient of $\nu^i\mu_1^{l_1}\cdots\mu_k^{l_k}$ in the Euclidean volume polynomial 
    $$f(\nu,\mu_1,\dots,\mu_k) = \Vol_{\R^{|\l|+i}}(\nu  \hat C^{\l,\r}+\mu_1 \hat C^{\l,\r}_1+\cdots+\mu_k \hat C^{\l,\r}_k).$$
    We have an orthogonal decomposition of the ambient space as $\R^{l_1+\cdots+l_k+i}=V_1\oplus\cdots\oplus V_k\oplus W,$
    where $\dim V_j = l_j$, and $\dim W=i$. Since all the polytopes $\hat C^{\l,\r}, \hat C^{\l,\r}_1,\dots, \hat C^{\l,\r}_k$ have a product 
    description which respects this orthogonal decomposition, $f$ equals the product of $q$ and the product of the normalized volume of $\nu  \hat C^{\l,\r}+\mu_1 \hat C^{\l,\r}_1+\cdots+\mu_k \hat C^{\l,\r}_k$ restricted to each term in the orthogonal decomposition. Note that the factor of $q$ cancels out.

    In block $W$, $\hat C^{\l,\r}$ has the term $\set{0^i}$, a trivial polytope, which contributes zero volume. Each $\hat C^{\l,\r}_j$ has the 
    term $ C_i$ and so contributes $\mu_j C_i$ to the sum. Therefore 
    $$\Vol^{\norm}_W(\nu \hat C^{\l,\r}+\mu_1\hat C^{\l,\r}_1+\cdots+\mu_k\hat C^{\l,\r}_k)=\Vol^{\norm}_{\R^i}((\mu_1+\cdots+\mu_k) C_i)=|\mu|^i,$$
    where $|\mu|:=\mu_1+\cdots+\mu_k$, since Euclidean volume in $\R^i$ is homogeneous of degree $i$, and the normalized $i$-volume of the standard 
    $i$-simplex $C_i$ is $1$.
        
    Let $s=1,\dots, k$. In block $V_s$, $\hat C^{\l,\r}$ has the term $r_sC_{l_s}$, so contributes $\nu r_sC_{l_s}$ to the sum. $\hat C^{\l,\r}_s$ has 
    the term $(r_s-1)C_{l_s}$, so contributes $\mu_s(r_s-1)C_{l_s}$ to the sum. And for each $j\in\set{1,\dots,k}\setminus\set{s}$, 
    $\hat C^{\l,\r}_j$ contributes $\mu_j r_sC_{l_s}$ to the sum. Hence
    $$\Vol^{\norm}_{V_s}(\nu \hat C^{\l,\r}+\mu_1\hat C^{\l,\r}_1+\cdots+\mu_k\hat C^{\l,\r}_k)=\Vol^{\norm}_{\R^{l_s}}((r_s(\nu+|\mu|)-\mu_s)C_{l_s})=(r_s(\nu+|\mu|)-\mu_s)^{l_s}.$$

    Therefore, \eqref{eq:mixed-volume} is the coefficient of $\nu^i\mu_1^{l_1}\cdots\mu_k^{l_k}$ in the expression 
    \begin{equation}\label{eq:G}
        |\mu|^i\prod_{s=1}^k(r_s(\nu+|\mu|)-\mu_s)^{l_s}.
    \end{equation}
    In \eqref{eq:G}, $\nu$ does not appear in $|\mu|^i$, so it must come from the product. By the binomial theorem, 
    \begin{equation}\label{eq:first-binom}
    \prod_{s=1}^k(r_s(\nu+|\mu|)-\mu_s)^{l_s}=\prod_{s=1}^k\sum_{\alpha_s=0}^{l_s}\binom{l_s}{\alpha_s}(r_s\nu)^{\alpha_s}
    (r_s|\mu|-\mu_s)^{l_s-\alpha_s}.
    \end{equation}
    The exponent of $\nu$ appearing in \eqref{eq:first-binom} is $\alpha_1+\cdots+\alpha_k$. Since we need to extract $\nu^i$ from this 
    expression, this sum must equal $i$. Therefore the coefficient of $\nu^i$ in \eqref{eq:G} is 
    \begin{equation}\label{eq:coeff-lambda-G}
        |\mu|^i\sum_{\balpha\in\AA}\prod_{s=1}^k\binom{l_s}{\alpha_s}r_s^{\alpha_s}(r_s|\mu|-\mu_s)^{l_s-\alpha_s},
    \end{equation}
    where $\AA=\set{\balpha=(\alpha_1,\dots,\alpha_k)\in\Z_{\geq 0}^k\mid \alpha_j\leq l_j\ \forall j,\ |\balpha|=i}.$
    Via another binomial theorem expansion, we obtain that 
    $$(r_s|\mu|-\mu_s)^{l_s-\alpha_s}=\sum_{\gamma_s=0}^{l_s-\alpha_s}\binom{l_s-\alpha_s}{\gamma_s}(-1)^{\gamma_s}\mu_s^{\gamma_s}
    (r_s|\mu|)^{l_s-\alpha_s-\gamma_s}.$$
    Therefore \eqref{eq:coeff-lambda-G} equals
    \begin{multline}
        |\mu|^i\sum_{\balpha\in\AA}\prod_{s=1}^k\binom{l_s}{\alpha_s}r_s^{\alpha_s}\sum_{\gamma_s=0}^{l_s-\alpha_s}
        \binom{l_s-\alpha_s}{\gamma_s}(-1)^{\gamma_s}\mu_s^{\gamma_s}(r_s|\mu|)^{l_s-\alpha_s-\gamma_s} \\
        = \sum_{\balpha\in\AA}\sum_{\bgamma\in\CC}(-1)^{|\bgamma|}\mu_1^{\gamma_1}\cdots\mu_k^{\gamma_k}|\mu|^{|\l|-|\bgamma|}
        \prod_{s=1}^k r_s^{l_s-\gamma_s}\binom{l_s}{\alpha_s}\binom{l_s-\alpha_s}{\gamma_s},\label{eq:expanded-coeff-lambda-G}
    \end{multline}
    where $\CC = \set{\bgamma = (\gamma_1,\dots,\gamma_k)\in\Z_{\geq 0}^k\mid \gamma_s\leq l_s-\alpha_s\ \forall\ s=1,\dots,k}.$
    From \eqref{eq:expanded-coeff-lambda-G}, we see we need to extract the coefficient of $\mu_1^{l_1-\gamma_1}\cdots\mu_k^{l_k-\gamma_k},$ 
    which, by the multinomial theorem, is 
    \begin{equation}\label{eq:fully-expanded}
        \sum_{\balpha\in\AA}\sum_{\bgamma\in\CC}(-1)^{|\bgamma|}\binom{|\l|-|\bgamma|}{\l-\bgamma}\prod_{s=1}^k r_s^{l_s-\gamma_s}
        \binom{l_s}{\alpha_s}\binom{l_s-\alpha_s}{\gamma_s},
    \end{equation}
    where $\binom{|\l|-|\bgamma|}{\l-\bgamma}$ is the multinomial coefficient $\binom{|\l|-|\bgamma|}{l_1-\gamma_1,\dots,l_k-\gamma_k}$. 

    To simplify \eqref{eq:fully-expanded}, we will swap the order of summation. When we do so, we will be summing first over all $\bgamma$ such 
    that each $0\leq\gamma_s\leq l_s$, and then over each $\balpha$ such that each $0\leq\alpha_s\leq l_s-\gamma_s$, and $|\balpha|=i$. We will 
    also use the binomial coefficient identity
    $$\binom{l_s}{\alpha_s}\binom{l_s-\alpha_s}{\gamma_s}=\binom{l_s}{\gamma_s}\binom{l_s-\gamma_s}{\alpha_s}.$$
    After swapping the order of summation, we have 
    $$\sum_{\substack{\balpha=(\alpha_s) \\ 0\leq\alpha_s\leq l_s-\gamma_s \\ |\balpha|=i}}\prod_{s=1}^k \binom{l_s-\gamma_s}{\alpha_s}=
    \sum_{|\balpha|=i}\prod_{s=1}^k\binom{l_s-\gamma_s}{\alpha_s}=\binom{|\l|-|\bgamma|}{i},$$
    where the first equality follows from the observation that the binomial coefficient 
    $\binom{l_s-\gamma_s}{\alpha_s}$
    is nonzero only when $0\leq\alpha_s\leq l_s-\gamma_s$, so removing this restriction only introduces zero terms to the sum, and the second 
    equality follows from the multinomial Vandermonde identity. Therefore \eqref{eq:fully-expanded} simplifies to 
    $$\sum_{\substack{\bgamma=(\gamma_s) \\ 0\leq \gamma_s\leq l_s}}(-1)^{|\bgamma|}\binom{|\l|-|\bgamma|}{\l-\bgamma}\binom{|\l|-|\bgamma|}{i}
    \prod_{s=1}^k\binom{l_s}{\gamma_s}r_s^{l_s-\gamma_s}.$$
    Now we group terms by the sum of $\bgamma$, so write $j=|\bgamma|$ to obtain the expression in \eqref{eq:im-sectional-lo}.
\end{proof}

\section{The Hyperdeterminant \& Nash Equilibria}
\label{sec:corollaries}

In this section, we prove several corollaries of our main results. First, we specialize Theorem~\ref{thm:sectional-lo-im} to pure 
independence models (all $r_i=1$).

\begin{corollary}\label{coro:segre-sectional}
    Let $\m=(m_1,\dots,m_k)$, $\vec1=(1,\dots,1)$, and $\l=\m-\vec1$. For $i=0,1,\dots,|\l|$, the $i$-th sectional LO degree of the independence 
    model $\MM_{\m,\vec1}$, is 
    \begin{equation}\label{eq:segre-sectional-lo}
        \sigma_i(\MM_{\m,\vec1})=\sum_{j=0}^{|\l|-i}(-1)^j\binom{|\l|-j}{i}\sum_{\substack{\bgamma=(\gamma_s) \\ 0\leq \gamma_s\leq l_s \\ 
        |\bgamma|=j}}\binom{|\l|-j}{\l-\bgamma}\prod_{s=1}^k\binom{l_s}{\gamma_s}.
    \end{equation}
\end{corollary}

Next, we consider two combinatorial results which follow from Corollary~\ref{coro:segre-sectional}. Let $\m=(m_1,\dots,m_k)$. Our first result 
concerns the 
\emph{hyperdeterminant} $H_\m$ of format $m_1\times\cdots\times m_k$ \cite[Chapter 14]{GKZ94}, the generalization of the determinant to a tensor 
of format $m_1\times\cdots\times m_k$. For an introduction to tensors, see \cite[Chapter 12]{BKS24}. Let $\vec1=(1,\dots,1)$ and $\l=\m-\vec1$. 
The variety $\VV_{\m,\vec1}$ is the image of the 
Segre embedding 
$$\P^{l_1}\times\cdots\times\P^{l_k}\hookrightarrow\P^{m_1m_2\cdots m_k-1}.$$ 
When the dual variety of $\VV_{\m,\vec1}$ is a hypersurface, $H_{\m}$ is defined to be the equation of $\VV_{\m,\vec1}^\vee$. When the dual variety of $\VV_{\m,\vec1}$ has codimension at least $2$, we set $H_{\m}=1$. The 
hyperdeterminant $H_{\m}$ is a polynomial in the coordinates of the dual space $\P^{(m_1m_2\cdots m_k-1)\vee}$. By \cite[Chapter 14, Theorem 1.3]{GKZ94}, $H_{\m}$ is nontrivial if and only if $m_i+k\leq 2+\sum_{j\neq i}m_j$ for all $i=1,\dots,k$. By \eqref{eq:segre-veronese-polar} with $i=0$, the 
degree of $H_{\m}$ is equal to 
\begin{equation}\label{eq:hyperdet-total-deg}
    \delta_0(\VV_{\m,\vec1})=\sum_{j=0}^{|\l|}(-1)^j(|\l|-j+1)\sum_{\substack{\bgamma=(\gamma_s) \\ 0\leq \gamma_s\leq l_s \\ 
|\bgamma|=j}}\binom{|\l|-j}{\l-\bgamma}\prod_{s=1}^k\binom{l_s+1}{\gamma_s}.
\end{equation}
In particular, when $H_{\m}$ is trivial, \eqref{eq:hyperdet-total-deg} is zero.
When $\m=\vec2=(2,\dots,2)$, \eqref{eq:hyperdet-total-deg} equals \eqref{eq:k-bit-deltas} with $i=0$, and the first few values are $0, 2, 4, 24, 128, 880, 6816, 60032$ for $k=1,\dots,8$ (see \cite[Sequence A087981]{OEIS}).

\begin{corollary}\label{coro:hyperdet}
    The degree of the hyperdeterminant $H_{\m}$ of format $m_1\times\cdots\times m_k$ in any of its individual variables is equal to the linear 
    optimization degree 
    of the independence model $\MM_{\m,\vec1}$, which is given by 
    \begin{equation}\label{eq:segre-lo}
        \sigma_0(\MM_{\m,\vec1})=\sum_{j=0}^{|\l|}(-1)^j\sum_{\substack{\bgamma=(\gamma_s) \\ 0\leq \gamma_s\leq l_s \\ 
        |\bgamma|=j}}\binom{|\l|-j}{\l-\bgamma}\prod_{s=1}^k\binom{l_s}{\gamma_s}.
    \end{equation}
\end{corollary}
For $\m=\vec2$, the hyperdeterminant of format $2\times\cdots\times 2$ is $H_{\vec2}$, and its degree in any of the individual variables equals \eqref{eq:k-bit-sigmas} with $i=0$.
In this case, the first few values of \eqref{eq:segre-lo} are $0, 1, 2, 9, 44, 265, 1854, 14833$ for $k=1,\dots,8$. This counts the number of 
\emph{derangements} of size $k$: 
permutations of size $k$ with no fixed points \cite[Sequence A000166]{OEIS}. The hyperdeterminant of format $2\times2\times2$ has $12$ terms 
and can be computed easily.
But for $k>3$, computing the hyperdeterminant becomes very challenging. Indeed, the hyperdeterminant of format $2\times 2\times 2\times 2$ is a 
polynomial with $2{,}894{,}276$ terms \cite{HSYY08}.

\begin{proof}
    Let $\C^\m$ denote the space of complex tensors of format $m_1\times\cdots\times m_k$. Then $H_\m$ is a polynomial in the entries of a 
    tensor $z=(z_\alpha)_{\alpha\in[\m]}\in\C^m$, where $[\m]=[m_1]\times\cdots\times[m_k]$ and $[m]=\set{0,1,\dots,m-1}$. By 
    \cite[Chapter 14, Proposition 1.8]{GKZ94}, $H_\m$ is invariant under permutation of the indices $\alpha$, so the degree of $H_\m$ in any of the 
    individual variables $z_\alpha$ is the same, and we denote this degree by $d$. By \eqref{eq:discrim-sub}, 
    $$P_\m(y_0,\set{y_\alpha}):=\Delta_{\overline{\MM_{\m,\vec1}}}(y_0,\set{y_\alpha})=H_\m(y+y_01^\m),$$
    where $y=(y_\alpha)\in\C^\m$ is a tensor of variables and $1^\m\in\C^\m$ is the tensor with every entry equal to $1$. Let 
    $\set{e_0,e_1,\dots,e_{l_i}}$ be the standard basis of $\C^{m_i}$. Then 
    $$1^\m=(e_0+e_1+\cdots+e_{l_1})\otimes\cdots\otimes (e_0+e_1+\cdots+e_{l_k}).$$
    Let $A_i\in\SL_{m_i}(\C)$ be the $m_i\times m_i$ matrix with diagonal entries equal to $1$, superdiagonal entries equal to $-1$, and all 
    other entries zero. Let $g=(A_1,\dots,A_k)\in\SL_{\m}(\C):=\prod_{i=1}^k\SL_{m_i}(\C)$. Since $A_i(e_0+\cdots+e_{l_i})=e_{l_i}$, we see that 
    $g\cdot1^\m=e_{\l}$, the standard basis vector of $\C^\m$ whose $\l$-entry is $1$ and all other entries are zero. By 
    \cite[Chapter 14, Proposition 1.4]{GKZ94}, the hyperdeterminant $H_\m$ is invariant under the action of $\SL_{\m}(\C)$. In particular, 
    $H_\m(y+y_01^\m)=H_\m(w+y_0e_{\l})$, where $w=g\cdot y$. In the tensor $w+y_0e_{\l}$, $y_0$ appears only in the $\l$-entry, which is 
    $w_{\l}+y_0$. We expand $H_\m$ as a polynomial in $z_{\l}$, and see that 
    $$H_\m(z)=\sum_{j=0}^d z_{\l}^jQ_j((z_\alpha)_{\alpha\neq\l}),$$
    where $Q_d\neq 0$. Substituting $z=w+y_0e_{\l}$, we obtain 
    $$P_\m(y_0,\set{y_\alpha})=\sum_{j=0}^d(w_{\l}+y_0)^jQ_j((w_\alpha)_{\alpha\neq\l}).$$
    Since $g$ is invertible, the entries of the tensor $w$ are algebraically independent, so $Q_d((w_\alpha)_{\alpha\neq\l})\neq 0$. Hence the degree of 
    $P_\m$ in the variable $y_0$ equals $d$. 

    By Theorem~\ref{thm:discr-deg}, $d$ equals the LO degree of the independence model $\MM_{\m,\vec1}$. Then \eqref{eq:segre-lo} follows from 
    setting $i=0$ in \eqref{eq:segre-sectional-lo}.
\end{proof}

Our next corollary provides a formula for counting Nash equilibria in certain games. For an introduction to Nash equilibria, see 
\cite[Chapter 6]{Stu02}.

\begin{theorem}
    Let $\m=(m_1,\dots,m_k)$. The maximum number of totally mixed Nash equilibria in a $k$-player game where player $i$ has exactly 
    $m_i$ pure strategies is equal to the linear optimization degree of the independence model $\MM_{\m,\vec1}$, which is given by 
    \eqref{eq:segre-lo}.
\end{theorem}
For example, from the entry corresponding to the independence model $(3,3,3,3)$ in Table~\ref{tab:data-table}, we see that the maximum number of totally 
mixed Nash equilibria in a $4$ player game where each player has $3$ pure strategies is $297$. 
\begin{proof}
    For the construction of the polynomial system whose solutions are the maximum number of Nash equilibria defined above, see 
    \cite[Chapter 6]{Stu02}. Let $\vec1=(1,\dots,1)$ and $\l=\m-\vec1$. By \cite[Corollary 6.7]{Stu02}, the number of these Nash equilibria is 
    given by the number of zeroes of a generic sparse monomial system with support 
    \begin{equation}\label{eq:nash-polytopes}
        \set{\underbrace{C^{\l,\vec1}_1,\dots,C^{\l,\vec1}_1}_{l_1},\dots,\underbrace{C^{\l,\vec1}_k,\dots, C^{\l,\vec1}_k}_{l_k}},
    \end{equation}
    where $C^{\l,\vec1}_s$ is defined in \eqref{eq:polytope-derivs}. By Lemma~\ref{lem:independence-model-is-nice}, this is the support of the 
    system whose zeroes are the critical points of a generic linear functional restricted to the nonsingular locus of $\MM_{\m,\vec1}$. By \cite{MM97} (see also \cite[Theorem 6.8]{Stu02}), the maximum number of such Nash equilibria is equal to the mixed volume of the polytopes in \eqref{eq:nash-polytopes}. Then conclude by Theorem~\ref{thm:sectional-lo-im}.
\end{proof}

\bigskip \bigskip

\noindent {\bf Acknowledgments}: The author would like to thank Jose Rodriguez for helpful comments on a 
draft presentation based on a preliminary version of this article.

\bigskip

\noindent {\bf 2020 Mathematics Subject Classification}: 62R01, 14C17, 90C26.

\bigskip \medskip

\noindent {\bf AI Declaration}:
We acknowledge the use of Gemini models 3.1 Pro/4 Hydrogen/4 Neon (Google) in the development and review of some of the arguments in the paper, as well 
as for exploratory calculations and proofreading. In particular, we used LLMs to help simplify the calculation of the mixed volumes in 
Example~\ref{eg:hirzebruch-sectional-LO} and in the proof of Theorem~\ref{thm:sectional-lo-im}. The idea for the positivity argument in the 
proof of Theorem~\ref{thm:lo-gaps}, and the corresponding references to \cite{Ful98}, came from LLMs. Additionally, LLMs were used to refine the proofs 
of Theorems~\ref{thm:discr-deg}, \ref{thm:lo-gaps}, \ref{thm:toric-mixed-volume}, and \ref{thm:polynomial-case}, Proposition~\ref{prop:toric-projective-closure}, Lemmas~\ref{lem:generic-poly-to-mono} 
and \ref{lem:independence-model-is-nice}, and Corollary~\ref{coro:hyperdet}. We take full
responsibility for the contents of this paper.

\bigskip
\bigskip \bigskip
		
\footnotesize
\noindent {\bf Author's address:}
		
\smallskip
		
\noindent  Madeleine Goertz, UC Berkeley \hfill \url{m.goertz@berkeley.edu}
		
\end{document}